\documentclass[10pt,twocolumn,twoside,nofonttune]{IEEEtran}
\usepackage[T1]{fontenc}
\usepackage{amsmath,amsfonts}

\usepackage{algorithm}
\usepackage{array}
\usepackage[caption=false,font=normalsize,labelfont=sf,textfont=sf]{subfig}
\usepackage{textcomp}
\usepackage{stfloats}
\usepackage{url}
\usepackage{verbatim}
\usepackage{graphicx}
\usepackage{cite}
\usepackage[noend]{algpseudocode}
\usepackage{bm}
\usepackage{shortcuts}

\usepackage{amssymb}
\usepackage{amsthm}
\usepackage{enumitem}
\usepackage[colorlinks=true,citecolor=blue,linkcolor=black,urlcolor=blue]{hyperref}

\newtheorem{theorem}{Theorem}
\newtheorem{lemma}{Lemma}     %
\newtheorem{corollary}{Corollary}

\newtheorem{assumption}{Assumption}

\theoremstyle{definition}

\hypersetup{pdftitle={Dynamic Edge Weight Refinement for Decentralized Optimization over Directed Graphs},
  pdfauthor={Rongxing Du and Hoi-To Wai},hidelinks}
\begin{document}
\pagestyle{empty}

\title{Dynamic Edge Weight Refinement for Decentralized Optimization over Directed Graphs}
\author{Rongxing~Du and Hoi-To~Wai%
\thanks{The authors are with the Department of Systems Engineering and Engineering Management, The Chinese University of Hong Kong, Hong Kong SAR, China (e-mail: rxdu@se.cuhk.edu.hk, htwai@se.cuhk.edu.hk).}}

\maketitle
\thispagestyle{empty}

\begin{abstract}
The convergence of decentralized optimization is limited by the mixing matrix associated with the communication graph among agents, coupled together with the heterogeneity of local data. This paper proposes the first dynamic edge weight refinement mechanism that tunes the mixing matrix simultaneously with the decentralized optimization updates. We follow a myopic design to achieve the largest decrease in objective value per-iteration, which accounts for the time varying and data heterogeneity nature in the problem. To guarantee convergence, we developed new variants of decentralized optimization algorithms over time varying directed graphs. We showed that the overall algorithm finds an ${\cal O}( \log K / K^{2/3})$ stationary solution to a smooth (possibly non-convex) problem after $K$ iterations. Numerical experiments demonstrate the effectiveness of the proposed method.\end{abstract}


\section{Introduction}

Consider $n$ agents which seek a common decision variable $\prm \in \mathbb{R}^d$ and the following optimization problem:
\begin{equation}
    \min_{\prm\in\mathbb R^d}
    F(\prm)
    :=
    \frac{1}{n}\sum_{i=1}^{n} f_i(\prm),
    \label{eq:global_problem}
\end{equation}
where the smooth, possibly non-convex objective function $f_i:\mathbb R^d\rightarrow\mathbb R$ may collect the observations/data held by agent $i \in \{1,\ldots,n\}$. Similar problems to \eqref{eq:global_problem} have found applications in internet-of-things (IoT), sensor networks, signal processing, machine learning \cite{rabbat2004distributed,Overview_Of_Decentralized_Optimization,chang2020distributed, nedic2020distributed}, and many others.

We focus on decentralized optimization algorithms where the $n$ agents are connected over a communication graph, and they aim to tackle the common problem \eqref{eq:global_problem} by iteratively computing with local data and exchanging messages with their neighbors. Common decentralized gradient methods \cite{nedic2009distributed,lian2017can} operate through a ``consensus + gradient'' paradigm, where the gradient step is restricted to using local information (e.g., $\nabla f_i(\prm_i)$) of the agent and the consensus step computes a weighted average of the estimates received from its neighbors. The latter step is controlled by the \emph{edge weights}, denoted by the mixing matrix ${\bm A} \in \mathbb{R}^{n \times n}$, of the communication graph, which directly affects the convergence speed of the optimization algorithm \cite{nedic2018network}.

In many IoT application scenarios, accelerating the convergence of decentralized optimization algorithms is crucial due to limited communication and computation resources. Prior works have turned to optimizing the edge weights of the communication graph through analyzing the spectral properties of the mixing matrix ${\bm A}$. These works consider the doubly stochastic setting for ${\bm A}$ and focus on refinement of the edge weights when ${\bm A}$ is used in decentralized optimization on \emph{undirected graphs}. Earlier approaches \cite{xiao2004fast,boyd2004fastest} focused on designing the edge weights to minimize the second largest eigenvalue of ${\bm A}$ for faster consensus. This is motivated by the fact that the convergence rate of the consensus step is bounded by the spectral gap of the mixing matrix \cite{lian2017can}.
However, such approach ignores the heterogeneous nature of the local objective functions.
Recent works have thus turned to \emph{data-aware edge weight design}, where the heterogeneity of the local objective functions is taken into account when optimizing the communication graph. These approaches can be further categorized into \emph{offline} and \emph{online} methods.
For offline methods which design the edge weights before running the optimization algorithm, D-Cliques considered a supervised learning setting and proposed to form the mixing matrix with clusters of agents whose pooled label distributions approximate the global one \cite{bellet2022dcliques}, and STL-FW leveraged the label proportions of all agents to generate a sparse, doubly stochastic mixing matrix \cite{le2023refined}.
For online methods, the edge weights are adapted during the execution of the optimization algorithm based on the current state of the agents. HA-DSGD proposed to aggregate information about the current gradients across the network to refine the edge weights \cite{dandi2022data}, while AC-GT adapted the set of links used for averaging by pruning edges based on the disagreement between neighbors \cite{shah2024adaptive}. 
Notice that none of the above methods provide a fully decentralized and dynamic method for edge weight design, which is essential for applications in IoT systems.

To develop a fully adaptive system, our goal is to design a dynamic and decentralized edge refinement approach. Here, a particular challenge of developing the approach for optimization based on \emph{doubly stochastic mixing matrix} as in \cite{le2023refined, shah2024adaptive} is that it could be impractical to enforce the latter restriction. As we require both the column and row to sum to one, the column sums couple weight updates across the receiving agents. Now, even if an agent redistributes its incoming weights
without changing its row sum, every changed entry requires a compensating
change in another row to preserve the corresponding column sum, making it impossible to maintain doubly stochasticity without further communication between the agents.

The paper fills the above gap through considering decentralized algorithms for \eqref{eq:global_problem} with online decentralized edge refinement via two ingredients: (i) {\it row-stochastic communication} \cite{mai2019distributed,Xi-row} and (ii) adaptivity to {\it time varying directed graphs} by two-timescales step size control. In particular, we consider the row-stochastic decentralized gradient method ({\algnamedi}) \cite{ACC_paper, mai2019distributed} with edge weights refined dynamically as the algorithm progresses. Note that alternatives to {\algnamedi} include FROST \cite{Xi-row, xin2019frost}, FRSD \cite{ghaderyan2024frsd}, and Pull-Diag-GT \cite{liang2025pulldiag} which utilize gradient tracking to accelerate convergence but requires stronger conditions on the objective function.
The use of row-stochastic communication leads to row-independent constraints on the mixing matrix $\bm A$ where agents can refine their row-weights in parallel and use them in their model updates. 

On the other hand, for algorithms such as {\algnamedi} operating on {\it time varying} row-stochastic mixing matrices, attaining convergence to stationary solution of \eqref{eq:global_problem} is not trivial. The issue rests upon the fact that the left Perron vector is time varying and the consensus component in {\algnamedi} is required to track an average quantity. This is in contrast to the scenario for optimization on time varying doubly stochastic matrices \cite{nedic2009distributed}, where the latter maintain a constant (all-ones) left Perron vector.
Existing works provide mechanisms to compensate for this changing network influence. Push-sum combines column-stochastic mixing, which preserves sums, with local normalization. This mechanism supports convex convergence in subgradient-push and geometric convergence under strong convexity in Push-DIGing \cite{nedic2014distributed,Achieving-geometric-convergence}. For nonconvex objectives, SONATA combines perturbed push-sum with successive convex approximation, while stochastic gradient push and Push-ASGD establish stationarity guarantees using stochastic gradients~\cite{scutari2019distributed,assran2019stochastic,chen2025pushasgd}. Alternatively, the $\mathcal{AB}$/push--pull framework~\cite{xin2018ab,Push-Pull} combines row-stochastic model averaging with a column-stochastic gradient-tracking update, achieving linear convergence over time-varying digraphs for smooth strongly convex objectives as well as in extensions with heavy-ball or Nesterov momentum~\cite{nguyen2024acceleratedab, saadatniaki2020optimization}. However, these time-varying methods rely on column-stochastic mixing to handle topology changes, leaving open for the scenario of dynamic edge refinement using row-stochastic communication alone.

\begin{figure}[!t]
    \centering
    \includegraphics[width=0.49\columnwidth]{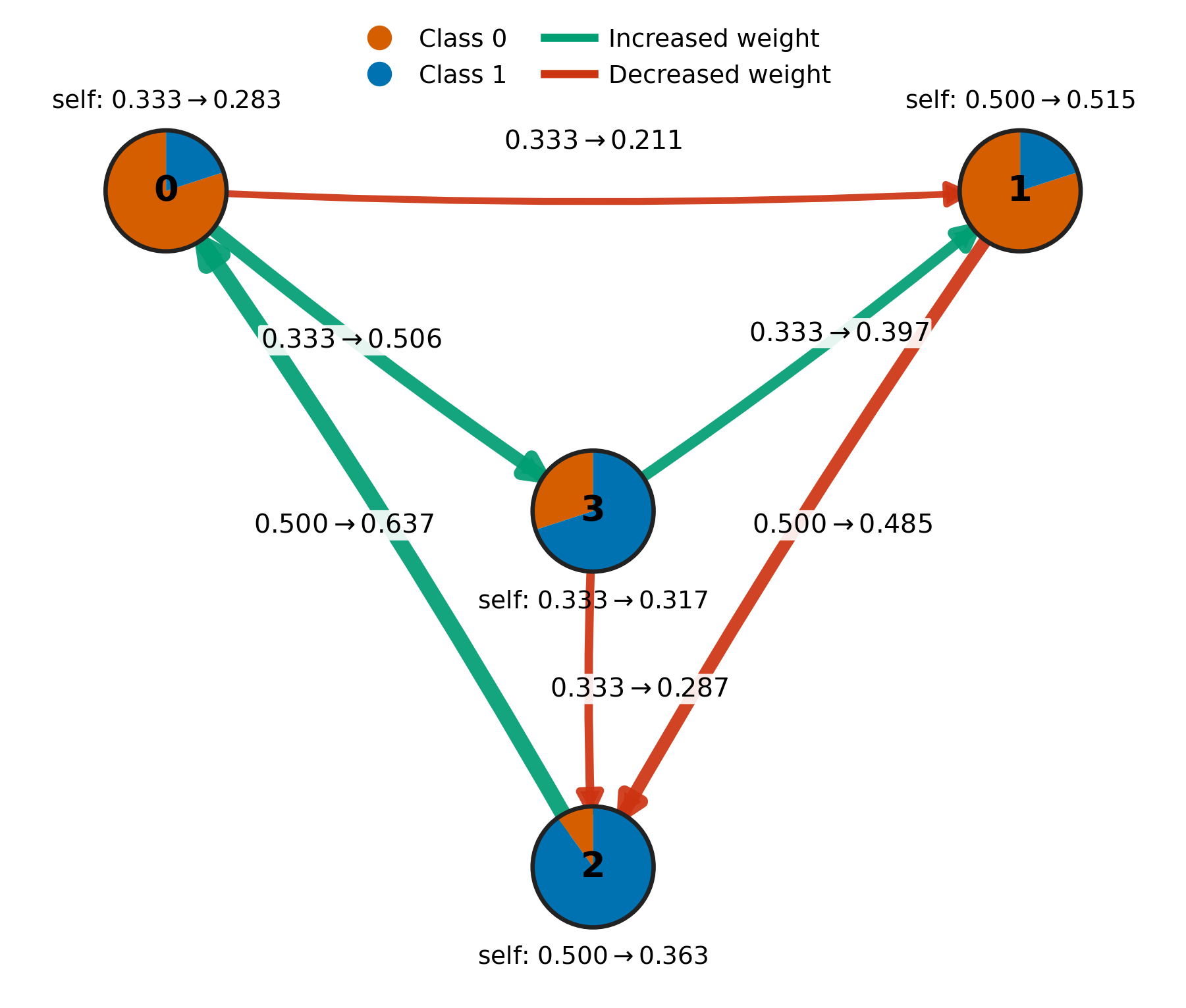}\hfill
    \includegraphics[width=0.49\columnwidth]{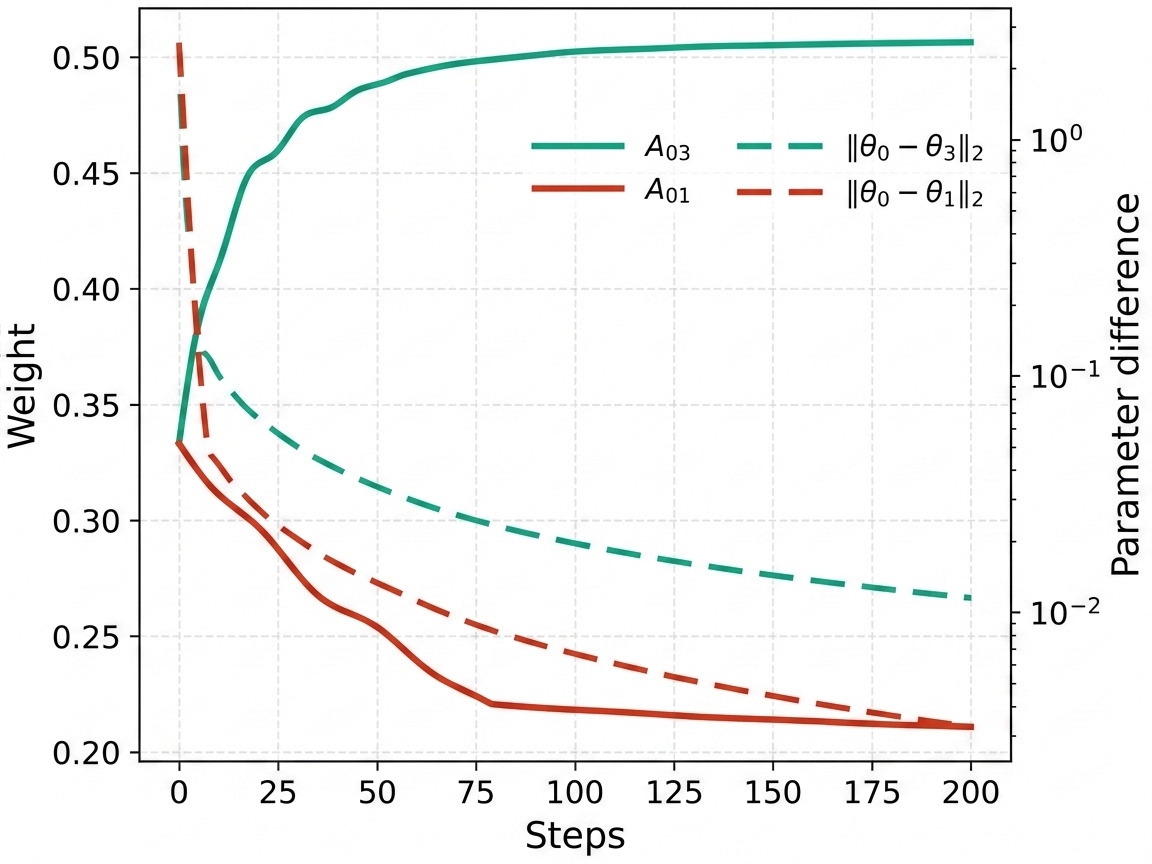}
    \caption{Dynamic edge weight refinement by {\algname} on a $4$-agent directed network. (Left) Adapted mixing graph, where pie charts indicate local class distributions, edge labels report initial $\to$ final weights, and green/red edges denote increased/decreased weights (thickness proportional to final weight). (Right) Evolution of weights and pairwise parameter differences at agent~$0$.}
    \label{fig:intro-illustration}
\end{figure}

In this paper, we develop a dynamic edge-refined directed graph decentralized gradient ({\algname}) algorithm that extends {\algnamedi} with dynamically improved edge weight. We make the following contributions:
\begin{itemize}[leftmargin=*]
    \item We develop two correction schemes for using {\algnamedi} with time varying row-stochastic mixing matrices to ensure convergence to stationary solution of \eqref{eq:global_problem}. An exponential moving average (EMA) correction uses the same matrix as model averaging and requires only incoming-neighbor communication. A column stochastic correction for networks that support reverse-direction communication.
    \item We derive a myopic edge-refinement criterion from a one-step bound on a potential involving the global objective and consensus error. We further derive a first-order optimization-friendly surrogate for this myopic design criteria. We quantify the approximation error of this surrogate and obtain decentralized row-wise updates using local estimates of network averages. 
    \item We establish convergence bounds that quantify the effects of weight variation, Perron-vector tracking error, and consensus error. Under the standard assumptions and a polynomial stepsize scheme, we show that {\algname} attains an $\mathcal{O}(\log K/K^{2/3})$ rate on the minimum squared global gradient norm over $K$ iterations, i.e., providing asymptotic convergence to a stationary solution of \eqref{eq:global_problem}.
\end{itemize}
As an illustration, Fig.~\ref{fig:intro-illustration} highlights the data-aware behavior of {\algname}. We observe that {\algname} automatically shifts weight toward neighbors with complementary data, thereby compensating for local data imbalance. Intuitively, heterogeneous neighbors sustain larger model disagreement during training, which serves as a local signal to prioritize more informative links; as the agents approach consensus, this disagreement vanishes and the refined weights stabilize smoothly.

\vspace{.1cm}
\noindent {\bf Notations.} We use \(\|\cdot\|\) and \(\|\cdot\|_2\) to denote the Euclidean norm for vectors, whereas, for matrices, \(\|\cdot\|_2\) and \(\|\cdot\|_F\) denote the spectral and Frobenius norms, respectively.
We use boldface letters to denote vectors and matrices, e.g., \(\bm x\) and \(\bm X\).

\section{Problem Formulation} \label{sec:problem}
Consider a directed communication network $\mathcal G=(\mathcal V,\mathcal E)$, where $\mathcal V=\{1,\ldots,n\}$ is the set of agents and $\mathcal E\subseteq\mathcal V\times\mathcal V$ is the set of directed communication links. 
The set membership $j\in\mathcal N_i^{\rm in}$ indicates that agent $i$ can receive information \emph{from} agent $j$, i.e., agent $j$ is in the \emph{in-neighborhood} set of agent $i$. 
The directed graph ${\cal G}$ is endowed with a possibly time-varying mixing matrix to enable decentralized optimization of \eqref{eq:global_problem}. To describe the set of admissible mixing matrices, we denote by $\mathcal A_{\mathcal G}$ the set of row-stochastic matrices induced by $\mathcal G$, i.e., 
\begin{equation} \label{eq:row_stochastic_matrix} 
    \mathcal A_{\mathcal G} = \left\{ {\bm A} \in \mathbb{R}_+^{n \times n} : {\bm A} {\bf 1} = {\bf 1},~~ A_{ij} = 0~\text{if}~j \notin {\cal N}_i^{\rm in} \right\}.
\end{equation}
For any irreducible and aperiodic $\bm A \in\mathcal A_{\mathcal G}$\footnote{In other words, the directed graph induced by the positive entries of \(\bm A\) is strongly connected and aperiodic.}, the Perron-Frobenius theorem guarantees that the left Perron vector $\bm\pi_{\bm A} \in \mathbb{R}^n$ exists and is unique satisfying  
\begin{equation} 
\bm\pi_{\bm A}^\top \bm A = \bm\pi_{\bm A}^\top, \qquad \bm\pi_{\bm A}^\top\bm 1=1, \qquad \bm\pi_{\bm A} > 0. \label{eq:left_perron_vector} 
\end{equation} 
The above implies the limit $\lim_{t\to\infty}\bm A^t = \bm 1\bm\pi_{\bm A}^{\top}$.
 
For problem \eqref{eq:global_problem}, we further consider the following set of standing assumptions:
\begin{assumption} \label{ass:objective-regularity}
For each $i\in\{1,\ldots,n\}$, the function $f_i:\mathbb R^d\rightarrow\mathbb R$ is continuously differentiable and $L$-smooth, i.e.,
\begin{equation}
    \|\nabla f_i(\bm u)-\nabla f_i(\bm v)\|
    \leq
    L\|\bm u-\bm v\|,
    \quad
    \forall \bm u,\bm v\in\mathbb R^d .
    \label{eq:ass-smoothness}
\end{equation}
\end{assumption}
\begin{assumption} \label{ass:bounded-gradient}
There exist constants $G<\infty$ and $\varsigma<\infty$ such that for each $i\in\{1,\ldots,n\}$,
\begin{equation}
    \|\nabla f_i(\bm u)\|\leq G,
    \quad
    \|\nabla f_i(\bm u)-\nabla F(\bm u)\|\leq \varsigma,
    \quad
    \forall \bm u\in\mathbb R^d .
    \label{eq:ass-gradient-bound}
\end{equation}
Moreover, for all $\prm \in \mathbb R^d$, $F(\prm) \geq F_{\inf}>-\infty$.
\end{assumption}
Both assumptions are standard for smooth (possibly non-convex) optimization, e.g., sigmoid loss and cross-entropy loss.

Our next endeavor is to introduce the directed graph decentralized gradient ({\algnamedi}) algorithm on \emph{time-varying graphs}.
To describe the algorithm, we let ${\bm A}^{(k+1)} \in \mathcal A_{\mathcal G}$ be the mixing matrix available at iteration $k$, for each agent $i \in \{1,\ldots,n\}$, the local decision variable is updated through:
\begin{equation} \label{eq:didgd_update_a}
\textstyle \prm_i^{k+1} = \sum_{j = 1}^n A_{ij}^{(k+1)} \prm_j^k - \gamma_k ( n c_i^k )^{-1} \nabla f_i( \prm_i^k ),
\end{equation}
where $\gamma_k>0$ is the {\algnamedi} stepsize that is non-increasing, and $c_i^k>0$ is an adaptive correction factor to be defined later.
As ${\bm A}^{(k+1)}$ is row-stochastic, the first part of \eqref{eq:didgd_update_a} takes a weighted average of the decision variables received from the \emph{in-neighbors} of agent $i$. The second part of \eqref{eq:didgd_update_a} is a scaled local gradient term which can be evaluated at agent $i$.
To simplify notation, collect the local decision variables and gradients into matrices as
\begin{equation}
    \Prm^k
    :=
    \begin{bmatrix}
        (\prm_1^k)^\top\\
        \vdots\\
        (\prm_n^k)^\top
    \end{bmatrix}, \quad
    \nabla {\bm f}( \Prm^k ) 
    := 
    \begin{bmatrix}
        ( \nabla f_1( \prm_1^k ) )^\top\\
        \vdots\\
        ( \nabla f_n( \prm_n^k ) )^\top
    \end{bmatrix}.
    \label{eq:stacked_variable}
\end{equation}
Eq.~\eqref{eq:didgd_update_a} can now be written as 
\beq \label{eq:didgd_update_a_matrix}
\Prm^{k+1} = {\bm A}^{(k+1)} \Prm^k - \gamma_k {\rm Diag}( n {\bm c}^k )^{-1} \nabla {\bm f}( \Prm^k ).
\eeq

To study the role of $c_i^k$, we consider the Perron-weighted average associated with the mixing matrix $\bm A^{(k+1)}$ used at iteration $k$.  Multiplying \eqref{eq:didgd_update_a_matrix} from the left by $\bm\pi_{\bm A^{(k+1)}}^\top$ gives
\begin{equation} \label{eq:weighted_avg_recur}
\textstyle \bm{\pi}_{\bm A^{(k+1)}}^\top \Prm^{k+1} = \bm{\pi}_{\bm A^{(k+1)}}^\top \Prm^{k} - \gamma_k \sum_{i=1}^n \frac{ [ \bm{\pi}_{\bm A^{(k+1)}} ]_i }{ n c_i^k } \nabla f_i( \prm_i^k ).
\end{equation}
In the special case when ${\bm A}^{(k)} = {\bm A}$ for all $k$, if $[ \bm{\pi}_{\bm A} ]_i \approx c_i^k$, then \eqref{eq:weighted_avg_recur} shows that the sequence $\{ \bm{\pi}_{\bm A}^\top {\Prm}^k \}_{k \geq 0}$ mimics the vanilla gradient descent applied on \eqref{eq:global_problem}. This observation has motivated \cite{ACC_paper} to compute ${\bm c}^k$ via an auxiliary recursion. In particular, it takes ${\bm c}^k = {\rm Diag}( {\bm Y}^k )$, and ${\bm Y}^{k+1} = {\bm A} {\bm Y}^k$ with ${\bm Y}^0 = {\bm I}_n$. Here, we observe that ${\bm Y}^{k} = {\bm A}^k$ and thus ${\bm c}^k = {\rm Diag}( {\bm Y}^k) \to \bm{\pi}_{\bm A}$ as $k \to \infty$.

For time-varying mixing matrices, the exact gradient correction in \eqref{eq:weighted_avg_recur} would require $\bm c^k$ to approximate $\bm\pi_{\bm A^{(k+1)}}$.  However, the correction state available at the beginning of iteration $k$ naturally targets the current Perron vector $\bm\pi_{\bm A^{(k)}}$.  The resulting one-step lag is controlled later by separating the correction-tracking error from the Perron-vector variation between $\bm A^{(k)}$ and $\bm A^{(k+1)}$.  Moreover, directly applying the recursion proposed by \cite{ACC_paper} gives ${\bm Y}^k = {\bm A}^{(k)} {\bm A}^{(k-1)} \cdots {\bm A}^{(1)}$, which does not in general track the instantaneous Perron vector $\bm\pi_{\bm A^{(k)}}$.
As a remedy, we concentrate on the setting when ${\bm A}^{(k)}$ converges to a static mixing matrix $\bar{\bm A}$ and propose two strategies for constructing the sequence $\{ {\bm c}^k \}$. 

\vspace{.1cm}
\noindent {\bf (I). Exponential Moving Average (EMA).} A reason for the failure of \cite{ACC_paper} with time varying ${\bm A}^{(k)}$ lies with the fact that the recursion does not recover the initialization ${\bm Y}^0 = {\bm I}$ even when ${\bm A}^{(k)}$ is a converging sequence.
To this end, we propose an EMA tracker which utilizes a forgetting step size sequence $\zeta_k \in [0,1)$ with $\zeta_k \to 0$. Using the initialization ${\bm Y}^0 = {\bm I}$, 
\begin{equation}
    {\bm Y}^{k+1}
    =
    \zeta_k\bm I
    +
    (1-\zeta_k)\bm A^{(k+1)} {\bm Y}^{k},
    \quad
    {\bm c}^k = {\rm Diag}( {\bm Y}^k ).
    \label{eq:ema_tracker_update}
\end{equation}
The reset term \(\zeta_k\bm I\) in \eqref{eq:ema_tracker_update} acts as a forgetting mechanism. It prevents the correction state from being anchored by the earliest mixing matrices and allows the diagonal correction \(\bm c^k\) to track the Perron vector induced by the latest mixing matrix.
The update retains the row-stochastic communication nature of the algorithm, i.e., agent $i$ may update its $n$-dimensional state as 
\begin{equation} \label{eq:ema_local_update} \textstyle
{\bm y}_i^{k+1} = \zeta_k {\bm e}_i + (1-\zeta_k) \sum_{j=1}^n A_{ij}^{(k+1)} {\bm y}_j^k ,
\end{equation}
where ${\bm e}_i$ is the $i$th canonical basis vector. 
When $\zeta_k \to 0$, the above recursion is reduced to that of
\cite{ACC_paper}.  If
$\|\bm A^{(k+1)}-\bm A^{(k)}\|_F=o(\zeta_k)$, the reset scale dominates
the Perron-vector variation, which allows $\{\bm c^k\}$ to track
$\{\bm\pi_{\bm A^{(k)}}\}$; this relation is quantified in
Section~\ref{sec:convergence-lemmas}.
We shall refer to the resultant algorithm as {\algnamediema}.

\vspace{.1cm}
\noindent {\bf (II). Column-Stochastic Communication.} The second strategy is applicable to the case when the agents can communicate over a reverse directed graph induced by $({\bm A}^{(k+1)})^\top$ at iteration $k$. For example, each agent $i$ can receive information from its \emph{out-neighbors}. In this case, we take 
\begin{equation} \label{eq:col-stoc-recur}
    {\bm c}^{k+1} = ({\bm A}^{(k+1)})^\top {\bm c}^{k},
\end{equation}
with ${\bm c}^0$ being a positive vector normalized such that
\(\bm1^\top\bm c^0=1\).
Notice that agent $i$ updates with 
\beq \textstyle
c_i^{k+1} = \sum_{j=1}^n A_{ji}^{(k+1)} c_j^k,
\eeq 
which differs from the communication mechanism in \eqref{eq:ema_local_update}.
Unlike the direct application of \cite{ACC_paper} to time-varying row-stochastic matrices, the above strategy involves the running product of \emph{column-stochastic} matrices. 
Recursion \eqref{eq:col-stoc-recur} is thus equivalent to the update of a Markov chain with a time-varying transition matrix $({\bm A}^{(k)})^\top$. If ${\bm A}^{(k)} \to \bar{\bm A}$, intuitively the recursion \eqref{eq:col-stoc-recur} shall also converge to $\bm{\pi}_{\bar{\bm A}}$ as desired. We shall refer to the resultant algorithm as {\algnamedicol}.

\begin{algorithm}[t]
\caption{{\algnamedi} Algorithms on Time-Varying Graphs}
\label{alg:tv-didgd}
\begin{algorithmic}[1]
\State \textbf{Input:} $\{ \prm_i^0 \}_{i=1}^n$, $\{ \gamma_k \}_{k \geq 0}$, $T$, $\{ {\bm A}^{(k)} \}_{k \geq 0}$, and a choice of correction strategy: ({\algnamediema}) ${\bm Y}^0 = {\bm I}$, ${\bm c}^0 = {\bm 1}$, $\{ \zeta_k \}_{k \geq 0}$; or ({\algnamedicol}) ${\bm c}^0 \in \mathbb{R}_{++}^n$ with $\bm1^\top\bm c^0=1$.
\For{$k=0,1,\ldots,T-1$}
\State \texttt{/* Agent Updates in Parallel */}
\State \texttt{/* Update ${\bm A}^{(k)}$ via Algo.~2 or 3 */}
\For{$i=1,\ldots,n$}
\State $\prm_i^{k+1} = \sum_{j = 1}^n A_{ij}^{(k+1)} \prm_j^k - \gamma_k ( n c_i^k )^{-1} \nabla f_i( \prm_i^k )$.\vspace{.1cm}

\If{{\algnamediema} is used}
\State ${\bm y}_i^{k+1} = \zeta_k {\bm e}_i + (1-\zeta_k) \sum_{j=1}^n A_{ij}^{(k+1)} {\bm y}_j^k$.
\State Set $c_i^{k+1} = y_{ii}^{k+1}$.\vspace{.1cm}
\ElsIf{{\algnamedicol} is used}
\State $c_i^{k+1} = \sum_{j=1}^n A_{ji}^{(k+1)} c_j^k$.
\EndIf
\EndFor
\EndFor
\end{algorithmic}
\end{algorithm}

Finally, we summarize the {\algnamedi} algorithm on time-varying graphs together with the two variants above in Algorithm \ref{alg:tv-didgd}. Next, we shall study how to design the time-varying mixing matrix ${\bm A}^{(k)} \in \mathcal A_{\mathcal G}$ for accelerating the convergence of {\algnamedi}.

\section{Dynamical Edge-refined {\algnamedi} Algorithm}
\label{sec:edge-refinement}
This section develops the dynamical edge-refined directed graph decentralized gradient ({\algname}) algorithm for tackling \eqref{eq:global_problem}. The design of {\algname} consists of two ingredients: (i) a {\algnamedi} algorithm extended from \cite{ACC_paper} for time-varying mixing matrices, and (ii) a decentralized, dynamical edge-refinement routine for designing the sequence of mixing matrices $\{ {\bm A}^{(k)} \}_{k \geq 0}$. The missing proofs of this section can be found in Appendix \ref{app:section-iii}.

As we have already developed the {\algnamedi} algorithm for time-varying mixing matrices in Algorithm \ref{alg:tv-didgd}, we now concentrate on the second ingredient. Given an iteration budget $T$, an ideal situation is to design $\{ {\bm A}^{(k)} \}_{k = 1}^{T}$ such that the terminal iterates $\{ \prm_i^T \}_{i=1}^n$ are as close as possible to an optimal solution of $F(\prm)$, e.g., one may consider
\begin{equation} \label{eq:ideal_at} \textstyle
    \min_{ \{ {\bm A}^{(k)} \}_{k = 1}^{T} \subseteq \mathcal A_{\mathcal G}^T }~ 
    \sum_{i=1}^n F(\prm_i^T)
\end{equation}
However, \eqref{eq:ideal_at} is not a tractable problem as $\{ \prm_i^T \}_{i=1}^n$ depends on the entire sequence of $\{ {\bm A}^{(k)} \}_{k = 1}^{T}$ through the recursion \eqref{eq:didgd_update_a}. Our remedy is to utilize a myopic design that at each iteration $k$, it \emph{maximizes the descent of the global objective} and \emph{the convergence towards a consensual solution} for $\{ \prm_i^{k+1} \}_{i=1}^n$. 

At the $k$th iteration and given the local decision variables $\{ \prm_i^{k} \}_{i=1}^n$, we design ${\bm A}^{(k+1)} \in \mathcal A_{\mathcal G}$. Let the candidate mixing matrix be ${\bm A} \in \mathcal A_{\mathcal G}$; the prospective one-step update is
\begin{align}
    \Prm_k^{+}(\bm A)
    &:=
    {\bm A} \Prm^k-\gamma_k (n\operatorname{Diag}(\bm c^k))^{-1}\nabla\bm f(\Prm^k),
    \label{eq:prospective_one_step_update}
\end{align}
For any $\Prm \in \mathbb{R}^{n \times d}$ and Perron vector $\bm{\pi} \in \mathbb{R}_+^n$ with $\bm 1^\top \bm{\pi} = 1$, define the following potential function:
\begin{equation}
    {\cal V} ( \Prm ; \bm{\pi} )
    =
    F(\bm{\pi}^\top \Prm)
    +
    {\tt a} \|\Prm-\bm 1(\bm{\pi}^\top \Prm)\|_F^2, 
    \label{eq:generic_instantaneous_energy}
\end{equation}
where \( {\tt a} >0\) weights the consensus error to be defined later.  This potential measures the
global objective value and consensus error at $\Prm$.
To bound the prospective one-step descent of ${\cal V}(\cdot)$, we
consider candidate mixing matrices with a prescribed spectral gap.
For $\Delta \in(0,1]$, let
\begin{equation}
\begin{split}
\mathcal A_{\mathcal G}^{\Delta}:=\bigl\{\bm A\in
\mathcal A_{\mathcal G}:~&\bm A\text{ is irreducible and aperiodic},\\
&\rho(\bm A-\bm1\bm\pi_{\bm A}^{\top})
\leq1-\Delta\bigr\},
\end{split}
\label{eq:strong-connect}
\end{equation}
where $\rho(\cdot)$ denotes the spectral radius.
To facilitate the constrained matrix design below, fix a reference
mixing matrix $\overline{\bm A}\in\mathcal A_{\mathcal G}^{\bar\rho}$ for
some $\bar\rho\in(0,1]$ and $\delta\in(0,1)$, and parameterize the candidate
mixing matrix as
\begin{equation}
    \bm A=(1-\delta)\widehat{\bm A}
    +\delta\overline{\bm A},
    \quad
    \widehat{\bm A}\in\mathcal A_{\mathcal G}.
    \label{eq:global-reference-mixing}
\end{equation}
Here, $\widehat{\bm A}$ is the auxiliary row-stochastic mixing matrix to be
designed, whereas $\bm A$ is the actual mixing matrix used
in~\eqref{eq:prospective_one_step_update}. This combination preserves
the graph support and row stochasticity while ensuring a uniform spectral gap,
as formalized in our standing assumptions below.
\begin{assumption}[Uniform spectral gap]
\label{ass:strong-connectivity}
There exists $\rhomin>0$ such that
${\bm A}^{(k)}\in\mathcal A_{\mathcal G}^{\rhomin}$ for all $k\geq0$.
\end{assumption}
We also observe the following boundedness condition on the correction terms and iterates.
\begin{assumption}[Uniform boundedness]
\label{ass:correction-positivity}
There exist constants \(\cmin>0\) and $C_{\theta}<\infty$ such that
$\{ {\bm c}^k \}_{k \geq 0}$, $\{\Prm^k\}_{k\geq0}$ satisfy
\begin{equation}
    c_i^k\geq\cmin,
    \quad \forall i\in\{1,\ldots,n\},\quad \forall k\geq0 ,
    \label{eq:correction-positivity}
\end{equation}
\begin{equation}
    \|\Prm^k\|_F\leq\sqrt n C_{\theta},
    \quad \forall k\geq0.
    \label{eq:iterate-boundedness}
\end{equation}
\end{assumption}

We note that the
left Perron vector $\bm\pi_{\bm A}$ is Lipschitz continuous with respect to the
mixing matrix $\bm A$:
\begin{lemma}
\label{lem:perron-perturbation}
For any $\bm A,\bm A'\in\mathcal A_{\mathcal G}^{\rhomin}$,
\begin{equation}
    \|\bm\pi_{\bm A}-\bm\pi_{\bm A'}\|_2
    \leq \rhomin^{-1} {n^{3/2}}\,\|\bm A-\bm A'\|_F .
    \label{eq:perron-perturbation}
\end{equation}
\end{lemma}
\noindent For the following results, we set
\begin{align}
\label{eq:gamma bar}
    {\tt a} &=\frac{3L^2}{2n\rhomin},
    \quad
    \bar\gamma :=\min\left\{
    \frac{\rhomin\cmin}{8\sqrt{6}L},
    \frac{1}{8L},
    \frac{\cmin^2\rhomin^2}{576L^2}
    \right\}
\end{align}
and we observe:
\begin{lemma} \label{lem:generic_instantaneous_energy_descent}
Under Assumptions~\mbox{\ref{ass:objective-regularity}--\ref{ass:correction-positivity}},
suppose that
\(0<\gamma_k\leq \bar\gamma  \).
Then, for any ${\bm A}\in\mathcal A_{\mathcal G}^{\rhomin}$,
there exist constants $c_0,c_1>0$ and an iteration-dependent
coefficient $c_{2,k}>0$ such that
    \begin{align}
    & {\cal V}( \Prm_k^{+}( {\bm A} ) ; \bm{\pi}_{{\bm A}} ) - {\cal V}( \Prm^k ; \bm{\pi}_{{\bm A}^{(k)}} ) \leq c_1 \gamma_k \| {\bm P}_{ {\bm A} } \Prm_k^+ (\bm A) \|_F^2 \notag \\
    & + {\cal R}_k + c_{2,k} \| {\bm A} - {\bm A}^{(k)} \|_F^2 - c_0\gamma_k
    \|\nabla F( (\bm{\pi}_{{\bm A}^{(k)}})^\top \Prm^k)\|^2 \label{eq:generic_instantaneous_energy_descent} 
    \end{align}
    where ${\bm P}_{ {\bm A} } = {\bm I} - {\bf 1} \bm{\pi}_{ {\bm A} }^\top$ and ${\cal R}_k$ is a residual term that is independent of the candidate mixing matrix ${\bm A}$ [cf.~\eqref{eq:explicit-Rk}].
\end{lemma}

Omitting terms that are independent of ${\bm A}$ in \eqref{eq:generic_instantaneous_energy_descent}, we construct a myopic criterion from the ${\bm A}$-dependent terms. Observe
\begin{align}
    & \| {\bm P}_{ {\bm A} } \Prm_k^+ (\bm A) \|_F^2  =
    \left\|
        (\bm A-\bm 1\bm\pi_{\bm A}^{\top})\Prm^k
        -
        \gamma_k
        \bm P_{\bm A}\bm H^k
    \right\|_F^2  \label{eq:prospective_consensus_expansion} \\
    &=
    \left\|
        (\bm A-\bm 1\bm\pi_{\bm A}^{\top})\Prm^k
    \right\|_F^2
    +
    \gamma_k^2
    \left\|
        \bm P_{\bm A}\bm H^k
    \right\|_F^2                                                     \notag \\
    &\quad
    -2\gamma_k
    \left\langle
        (\bm A-\bm 1\bm\pi_{\bm A}^{\top})\Prm^k,\,
        \bm P_{\bm A} (n\operatorname{Diag}(\bm c^k))^{-1}\nabla\bm f(\Prm^k)
    \right\rangle, \notag
\end{align}
where ${\bm H}^k := (n\operatorname{Diag}(\bm c^k))^{-1}\nabla\bm f(\Prm^k)$.
The first term measures the disagreement induced by ${\bm A}$, and the third term couples this disagreement with a scaled local descent directions.  The remaining term is $\mathcal O(\gamma_k^2)$, and will be omitted from the myopic
criterion.

This gives the myopic edge-weight design:
\begin{equation} \label{eq:ideal_Ak}
    {\bm A}^{(k+1)} \in \argmin_{ {\bm A} \in \mathcal A_{\mathcal G}^{\rhomin} } J_k( {\bm A}; {\bm c}^k) + \frac{c_{2,k}}{c_1 \gamma_k} \| {\bm A} - {\bm A}^{(k)} \|_F^2,
\end{equation}
where the candidate-dependent criterion is
\begin{align}
    & J_k( {\bm A}; {\bm c}^k)
    :=
    \left\|
        (\bm A-\bm 1\bm\pi_{\bm A}^{\top})\Prm^k
    \right\|_F^2 
    \label{eq:edge_weight_design_function} \\
    & - 2\gamma_k \left\langle
        (\bm A-\bm 1\bm\pi_{\bm A}^{\top})\Prm^k,\,
        \bm P_{\bm A} (n\operatorname{Diag}(\bm c^k))^{-1}\nabla\bm f(\Prm^k) \notag
    \right\rangle .
\end{align}
Problem~\eqref{eq:ideal_Ak} minimizes the resulting approximation of
the candidate-dependent part of the one-step upper bound in
\eqref{eq:generic_instantaneous_energy_descent}. However, its direct solution is intractable to compute as the Perron vector depends on the candidate mixing matrix and the problem is coupled across agents.  We address the latter two issues in the remaining sections.

\subsection{Approximating Edge-Weight Refinement by Majorization}
\label{subsec:surrogate-accuracy}
The nonlinear dependence of $\bm\pi_{\bm A}$ on the candidate mixing matrix makes direct minimization of $J_k$ intractable. As a remedy, we freeze the Perron vector at the current mixing matrix and propose the following surrogate function:
\begin{align}
    &\hat J_k(\bm A;\bm c^k) :=
    \| (\bm A-\bm 1\bm\pi_{\bm A^{(k)}}^\top)\Prm^k\|_F^2 \label{eq:frozen-Perron-objective} \\
    &-2\gamma_k\left\langle
    (\bm A-\bm 1\bm\pi_{\bm A^{(k)}}^\top)\Prm^k,\,
    \bm P_{\bm A^{(k)}} (n\operatorname{Diag}(\bm c^k))^{-1}\nabla\bm f(\Prm^k) \right\rangle. \notag
\end{align}
Observe that $\hat J_k( {\bm A}; {\bm c}^k )$ is convex and differentiable w.r.t.~${\bm A}$. Consequently, in light of \eqref{eq:strong-connect}, \eqref{eq:global-reference-mixing}, we consider the following edge refinement recursion:
\begin{align}
    \widehat{\bm A}^{(k+1)}
    &=\Pi_{\mathcal A_{\mathcal G}}
    \left[\widehat{\bm A}^{(k)}-\eta_k
    \nabla_{\bm A}\hat J_k(\bm A^{(k)};\bm c^k)\right],
    \notag\\
    \bm A^{(k+1)}
    &=(1-\delta)\widehat{\bm A}^{(k+1)}
    +\delta\overline{\bm A}
    \label{eq:global-edge-projected-gradient}
\end{align}
to ensure that ${\bm A}^{(k)}$ remains in $\mathcal A_{\mathcal G}^{\rhomin}$ for all $k$. Furthermore,
\begin{align}
    &\nabla_{\bm A}\hat J_k(\bm A^{(k)};\bm c^k) \notag\\
    &\quad=2\left[
    (\bm A^{(k)}-\bm1\bm\pi_{\bm A^{(k)}}^\top)\Prm^k
    -\gamma_k\bm P_{\bm A^{(k)}}\bm H^k
    \right](\Prm^k)^\top.
    \label{eq:global-frozen-Perron-gradient}
\end{align}
Here, $\eta_k>0$ is a step size and $\Pi_{\mathcal A_{\mathcal G}}[\cdot]$ denotes the projection onto $\mathcal A_{\mathcal G}$. Notice that the set ${\cal A}_{\cal G}$ is the Cartesian product of $n$ simplices, and the projection can be computed by each agent projecting its local row onto the corresponding simplex.

Our next endeavor is to show that with a properly chosen regularizer, \eqref{eq:frozen-Perron-objective} majorizes the original objective $J_k(\cdot)$ and for sufficiently small step size $\eta_k$, a projected gradient step based on \eqref{eq:global-frozen-Perron-gradient} decreases the original objective $J_k(\cdot)$.
Define:
\begin{align}
\epsilon_k:=\frac{n^2}{\rhomin}\Big[
&\|\bm P_{\bm A^{(k)}}\Prm^k\|_F
\|\bm A^{(k)}\bm P_{\bm A^{(k)}}\Prm^k\|_F \notag\\
&+\gamma_k\|\bm P_{\bm A^{(k)}}\bm H^k\|_F
\|\bm A^{(k)}\bm P_{\bm A^{(k)}}\Prm^k\|_F \notag\\
&+\gamma_k\|\bm P_{\bm A^{(k)}}\Prm^k\|_F
\|\bm P_{\bm A^{(k)}}\bm H^k\|_F\Big],
\label{eq:J-Sk-definition}
\end{align}
We observe the following lemma: 
\begin{lemma}
\label{lem:surrogate-error-rate}
Under Assumptions~\mbox{\ref{ass:objective-regularity}--\ref{ass:strong-connectivity}},
suppose that \(0<\gamma_k\leq \bar\gamma\) for all \(k\geq0\). Then for any $k \geq 1$, there exist \(q\in(0,1)\) and a constant
\(\overline Q> 1 \), %
such that, for every
\(\bm A\in\mathcal A_{\mathcal G}^{\rhomin}\),
\begin{align}
    &J_k(\bm A;\bm c^k)
    \leq \hat J_k(\bm A;\bm c^k) + \overline{Q} \, \|\bm A-\bm A^{(k)}\|_F^2+ \epsilon_k^2,
    \label{eq:J-total-majorization}
\end{align}
where 
\begin{align}
    \epsilon_k^2
    =\mathcal O\!\Bigg(\Bigg[
    \sum_{s=0}^{k-1}q^{k-1-s}\Big(
    \gamma_s^2
    +\|\bm A^{(s+1)}-\bm A^{(s)}\|_F^2
    \Big)\Bigg]^2\Bigg).
    \label{eq:J-epsilon-convolution}
\end{align}
\end{lemma}
\noindent If $\gamma_k \to 0$ and $\|\bm A^{(k+1)}-\bm A^{(k)}\|_F \to 0$ as $k \to \infty$, then $\epsilon_k \to 0$. As such, $\hat J_k$ approximates a majorant of the original objective $J_k$ in the limit as $k \to \infty$.

From \eqref{eq:global-frozen-Perron-gradient}, we notice that $\nabla_{\bm A} \hat{J}_k( {\bm A}^{(k)} ; {\bm c}^k )$ is bounded and thus $\| {\bm A}^{(k+1)} - {\bm A}^{(k)} \|_F = {\cal O}( \eta_k )$. Subsequently, it holds
\begin{align} \textstyle
\epsilon_k = \mathcal O \left(
\sum_{s=0}^{k-1}q^{k-1-s}
(\gamma_s^2+\eta_s^2)\right) .
\label{eq:J-first-order-gamma-eta-bound}
\end{align}
We observe the following lemma:
\begin{lemma}
\label{prop:frozen-Perron-first-order}
Under the conditions of Lemma~\ref{lem:surrogate-error-rate}, suppose that
\begin{align}
&\left(\frac{1}{\eta_k(1-\delta)}
-\|\Prm^k\|_2^2-\overline Q 
-\frac{c_{2,k}}{c_1\gamma_k}\right)
\notag\\
&\qquad\times
\|\bm A^{(k+1)}-\bm A^{(k)}\|_F^2>\epsilon_k^2.
\label{eq:J-strict-objective-descent-condition}
\end{align}
Then
\begin{align}
&J_k(\bm A^{(k+1)};\bm c^k)
+\frac{c_{2,k}}{c_1\gamma_k}
\|\bm A^{(k+1)}-\bm A^{(k)}\|_F^2
<J_k(\bm A^{(k)};\bm c^k).
\label{eq:J-strict-objective-descent}
\end{align}
\end{lemma} 
\noindent If the step sizes are chosen such that $\frac{1}{\eta_k} \gg \frac{1}{\gamma_k^2}$, then the condition \eqref{eq:J-strict-objective-descent-condition} holds if 
\begin{equation}
\|\bm A^{(k+1)}-\bm A^{(k)}\|_F^2 > \underline{\tt c} \cdot \eta_k \epsilon_k^2
\end{equation}
for some constant $\underline{\tt c} > 0$. Therefore, Lemma \ref{prop:frozen-Perron-first-order} shows that the projected gradient update in \eqref{eq:global-edge-projected-gradient} guarantees $J_k( {\bm A}^{(k+1)}; {\bm c}^k ) < J_k( {\bm A}^{(k)}; {\bm c}^k )$ until $\|\bm A^{(k+1)}-\bm A^{(k)}\|_F^2$ becomes smaller than $\underline{\tt c} \cdot \eta_k \epsilon_k^2$. On the other hand, we remark that $\frac{1}{\eta_k}\|\bm A^{(k+1)}-\bm A^{(k)}\|_F \approx 0$ implies that ${\bm A}^{(k)}$ is an approximate stationary solution of $J_k({\bm A}; {\bm c}^k)$. 

Finally, Algorithm~\ref{alg:global-edge-refined} summarizes the edge-refinement algorithm and shows its interaction with Algorithm \ref{alg:tv-didgd}.

\begin{algorithm}[t]
\caption{Myopic Edge-Refinement Algorithm}
\label{alg:global-edge-refined}
\begin{algorithmic}[1]
\State \textbf{Input:} $\{\prm_i^0\}_{i=1}^n$,
$\widehat{\bm A}^{(0)}\in\mathcal A_{\mathcal G}$,
$\overline{\bm A}\in\mathcal A_{\mathcal G}^{\bar\rho}$,
$\delta\in(0,1)$, $\{\gamma_k\}_{k\geq0}$,
$\{\eta_k\}_{k\geq0}$, $T$, and a
correction strategy with its initialization as specified in
Algorithm~\ref{alg:tv-didgd}.
\State Form $\bm A^{(0)}$ from
\eqref{eq:global-reference-mixing}.
\For{$k=0,1,\ldots,T-1$}
\State Form $\bm H^k$ and evaluate
$\nabla_{\bm A}\hat J_k(\bm A^{(k)};\bm c^k)$ from
\eqref{eq:global-frozen-Perron-gradient}.
\State Compute $\widehat{\bm A}^{(k+1)}$ and
$\bm A^{(k+1)}$ by
\eqref{eq:global-edge-projected-gradient}.
\State Using $\bm A^{(k+1)}$, update $\{\prm_i^{k+1}\}_{i=1}^n$ and other variables according to Line 5--11 of Algorithm~\ref{alg:tv-didgd}.
\EndFor
\end{algorithmic}
\end{algorithm}

\subsection{Practical Decentralized Implementation}
\label{subsec:decentralized-implementation}
This subsection describes the decentralized implementation of the edge-refinement algorithm. As we focus on row-stochastic mixing matrices, each row of ${\bm A}^{(k)}$ lies in a simplex. The projection in~\eqref{eq:global-edge-projected-gradient} can thus be carried out in a \emph{row-by-row} manner where agent \(i\) only needs the supported \(i\)th row of \(\nabla_{\bm A}\hat J_k(\bm A^{(k)};\bm c^k)\). We remark that this is a key distinction from prior works on edge-refinement in decentralized optimization, e.g., \cite{shah2024adaptive, le2023refined} require \emph{doubly stochastic} mixing matrices which cannot be optimized directly in a row-by-row fashion.

Our remaining task is to make the network-level quantities available through local communication. In the following, we propose a decentralized edge-refinement algorithm that keeps the time-varying {\algnamedi} recursion as the optimization layer, adds two dynamic trackers for the required network averages, and updates each row of the mixing matrix by a local simplex projection.
Consider the $i$th agent in the network, for each iteration, our goal is to evaluate the $i$th row of the edge-refinement direction in \eqref{eq:global-frozen-Perron-gradient}. 
Let $\Prm_{\mathcal N_i}^k :=[\prm_j^k]_{j\in\mathcal N_i^{\rm in}} \in\mathbb R^{d\times|\mathcal N_i^{\rm in}|}$ be the set of neighbor's current iterates for agent $i$, the desired edge refinement direction is given by
\begin{align}
    & \textstyle \left( \Prm_{\mathcal N_i}^k \right)^\top \left( \sum_{j\in\mathcal N_i^{\rm in}}A_{ij}^{(k)}\prm_j^k - \gamma_k \bm h_i^k 
    -\left(\Prm^k + \gamma_k {\bm H}^k \right)^\top\bm\pi_{\bm A^{(k)}} 
    \right),
    \label{eq:exact-local-edge-residual}
\end{align}
where $\bm h_i^k:= (n c_i^k)^{-1} \nabla f_i(\prm_i^k)$ is the $i$th row of ${\bm H}^k$.

\begin{algorithm}[t]
\caption{{\algname}: Decentralized Dynamic Edge Refinement}
\label{alg:decentralized-d3gd}
\begin{algorithmic}[1]
\State \textbf{Input:} $\{\prm_i^0\}_{i=1}^n$,
$\widehat{\bm A}^{(0)}\in\mathcal A_{\mathcal G}$,
$\overline{\bm A}\in\mathcal A_{\mathcal G}^{\bar\rho}$,
$\delta\in(0,1)$, $\{\gamma_k,\eta_k\}_{k\geq0}$, $T$, and a
correction strategy initialized as in Algorithm~\ref{alg:tv-didgd}.
\State Form $\bm A^{(0)}$ by \eqref{eq:global-reference-mixing}; set
$\bm h_i^0=(nc_i^0)^{-1}\nabla f_i(\prm_i^0)$,
$\bm z_i^0=\prm_i^0$, and $\bm s_i^0=\bm h_i^0$.
\For{$k=0,1,\ldots,T-1$}
\State \texttt{/* Agents operate in parallel. */}
\For{$i=1,\ldots,n$}
\State Receive $\prm_j^k$, $\bm z_j^k$, and $\bm s_j^k$
from $j\in\mathcal N_i^{\rm in}$.
\State Compute $\bm r_i^k$ by \eqref{eq:decentralized-edge-residual}
and $\bm g_i^k=(\Prm_{\mathcal N_i}^k)^\top\bm r_i^k$.
\State Update $\widehat{\bm a}_i^{(k+1)} = \Pi_{\mathcal A_i}\left[
    \widehat{\bm a}_i^{(k)}-\eta_k\bm g_i^k\right]$, where ${\cal A}_i$ denotes the simplex set. 
\State Form $A_{ij}^{(k+1)}=(1-\delta)\widehat A_{ij}^{(k+1)}
+\delta\overline A_{ij}$ for $j\in\mathcal N_i^{\rm in}$.
\State Update $\prm_i^{k+1}$ and other variables according to Line 6-11 of Algorithm \ref{alg:tv-didgd}.
\State Form $\bm h_i^{k+1}=(nc_i^{k+1})^{-1}
\nabla f_i(\prm_i^{k+1})$; update $\bm z_i^{k+1}$ and
$\bm s_i^{k+1}$ by
\eqref{eq:edge-parameter-tracker}--\eqref{eq:edge-gradient-tracker}.
\EndFor
\EndFor
\State \textbf{Output:} $\{\prm_i^T\}_{i=1}^n$ and $\bm A^{(T)}$.
\end{algorithmic}
\end{algorithm}

We observe from \eqref{eq:exact-local-edge-residual} that if the following local surrogates: 
\begin{equation}
    \bm z_i^k\approx(\Prm^k)^\top\bm\pi_{\bm A^{(k)}},
    \quad
    \bm s_i^k\approx(\bm H^k)^\top\bm\pi_{\bm A^{(k)}}
    \label{eq:edge-tracker-targets}
\end{equation}
are available, then the edge-refinement direction \eqref{eq:exact-local-edge-residual} can be formed at agent $i$. In particular, a heuristic choice for these surrogates is to use a dynamic consensus mechanisms that iteratively update $\bm z_i^k$ and $\bm s_i^k$ inspired by \cite{zhu2010discrete}, i.e.,
\begin{align}
    \bm z_i^{k+1}
    & \textstyle =\sum_{j\in\mathcal N_i^{\rm in}}
    A_{ij}^{(k+1)}\bm z_j^k
    +\prm_i^{k+1}-\prm_i^k,
    \label{eq:edge-parameter-tracker}\\
    \bm s_i^{k+1}
    & \textstyle =\sum_{j\in\mathcal N_i^{\rm in}}
    A_{ij}^{(k+1)}\bm s_j^k
    +\bm h_i^{k+1}-\bm h_i^k,
    \label{eq:edge-gradient-tracker}
\end{align}
with the initializations $\bm z_i^0=\prm_i^0$, $\bm s_i^0=\bm h_i^0$. Finally, denote 
\begin{equation}
    \textstyle \bm r_i^k
    :=
    \sum_{j\in\mathcal N_i^{\rm in}}
    A_{ij}^{(k)}\prm_j^k-\bm z_i^k
    -\gamma_k(\bm h_i^k-\bm s_i^k),
    \label{eq:decentralized-edge-residual}
\end{equation}
then ${\bm g}_i^k = \left( \Prm_{\mathcal N_i}^k \right)^\top {\bm r}_i^k$ serves as the approximate local edge-refinement  direction for agent $i$, and $\widehat{\bm a}^{(k+1)}$ can be computed locally.
We summarize the {\algname} algorithm in Algorithm \ref{alg:decentralized-d3gd}.

\section{Convergence Analysis}
\label{sec:convergence-lemmas}
This section establishes the convergence of the {\algname} algorithm to a stationary solution of~\eqref{eq:global_problem}, where the missing proofs will be relegated to Appendix \ref{app:section-iv}. We consider analyzing the general {\algnamedi} algorithm with a sequence of mixing matrices \(\{\bm A^{(k)}\}_{k\geq0}\) that, in addition to Assumption~\ref{ass:strong-connectivity}, satisfies the following two conditions:
\begin{assumption}
\label{ass:uniform-block-ergodicity}
There exist an integer $B_{\rm c}\geq1$ and a scalar
$\lambda_{\rm c}\in(0,1)$ such that
\begin{equation}
    \tau\big(\bm A^{(k+B_{\rm c}-1)}\cdots\bm A^{(k)}\big)
    \leq\lambda_{\rm c},
    \quad \forall k\geq0,
    \label{eq:uniform-block-ergodicity}
\end{equation}
where $\tau(\bm A):=\frac12\max_{i,j}\|\bm e_i^\top\bm A-\bm e_j^\top\bm A\|_1$
is the Dobrushin coefficient.
\end{assumption}
\begin{assumption}
\label{ass:rate-compatible-variation}
There exists a constant $C_{\rm topo}<\infty$ and a sequence $\{\eta_k\}$ such that, for all $k\geq0$,
\begin{equation}
    \|\bm A^{(k+1)}-\bm A^{(k)}\|_F
    \leq C_{\rm topo}\eta_k.
    \label{eq:rate-compatible-variation}
\end{equation}
\end{assumption}
\noindent
Assumption~\ref{ass:uniform-block-ergodicity} ensures contraction over communication blocks.
Lastly, Assumption~\ref{ass:rate-compatible-variation} bounds the rate of variation of the mixing matrices over time.
We shall verify Assumptions~\mbox{\ref{ass:strong-connectivity}--\ref{ass:rate-compatible-variation}} at the end of this section for the proposed {\algname} algorithm.

Our main convergence result is stated below.
\begin{theorem}
\label{thm:convergence}
Under Assumptions~\mbox{\ref{ass:objective-regularity}--
\ref{ass:rate-compatible-variation}}, set
$\Hprm^k:=\bm\pi_{\bm A^{(k)}}^\top\Prm^k$.
Suppose that $0<\gamma_{k+1}\leq\gamma_k\leq\bar\gamma$,
$\eta_k>0$, $0<\zeta_k<1$, and
$\gamma_{k+1}/\zeta_{k+1}\leq\gamma_k/\zeta_k$ for all $k\geq0$, where the value of $\bar\gamma$ is chosen according to \eqref{eq:gamma bar}.
Assume also that $\gamma_k\to0$, $\sum_{k\geq0}\gamma_k=\infty$,
$\eta_k/\gamma_k\to0$, and $\zeta_k\to0$.
There exists a constant $\mathbb{C}_0>0$, independent of $K$,
such that the iterates of Algorithm~\ref{alg:tv-didgd} satisfy,
for every $K\geq1$,
{
\thinmuskip=0mu \medmuskip=1mu \thickmuskip=1mu
\begin{equation}
\min_{0\leq k<K}\|\nabla F(\Hprm^k)\|^2
\leq\!\frac{\mathbb{C}_0\left[1+\sum_{k=0}^{K-1}\gamma_k\left(
\gamma_k^2+\zeta_k^2+\tfrac{\eta_k^2}{\gamma_k^2}
+\tfrac{\eta_k^2}{\zeta_k^2}\right)\right]}
{\sum_{k=0}^{K-1}\gamma_k}.
\label{eq:general-stationarity-convergence}
\end{equation}
}
\end{theorem}

\begin{corollary}
\label{cor:convergence-rate}
Under the conditions of Theorem~\ref{thm:convergence},
choose $\gamma_k=\gamma_0(k+1)^{-1/3}$,
$\eta_k\leq\eta_0(k+1)^{-2/3}$, and
$\zeta_k=\zeta_0(k+1)^{-1/3}$, with
$\gamma_0\leq\bar\gamma$ and $0<\zeta_0<1$.
There exist constants $\mathbb C_1,\mathbb C_2>0$,
independent of $K$, such that, for every $K\geq1$,
\begin{equation}
\min_{0\leq k<K}\|\nabla F(\Hprm^k)\|^2
\leq
\left[\mathbb C_1+\mathbb C_2\eta_0^2
(\gamma_0^{-2}+\zeta_0^{-2})\right]
\frac{\log K}{K^{2/3}}.
\label{eq:stationarity-rate}
\end{equation}
Here $\mathbb C_1$ absorbs initialization and the
$\gamma_0^2+\zeta_0^2$ terms, while the ratios
$\eta_0/\gamma_0$ and $\eta_0/\zeta_0$ expose the contribution
of edge variation relative to descent and Perron tracking.
\end{corollary}

Eq.~\eqref{eq:stationarity-rate} in the above corollary shows that the {\algnamedi} algorithm finds a ${\cal O}(\log K / K^{2/3})$ stationary solution to \eqref{eq:global_problem} in $K$ iterations. The same convergence rate holds for both {\algnamediema} and {\algnamedicol}. To our best knowledge, in the case for {\algnamediema}, this is the first convergent result for decentralized optimization on time varying row-stochastic directed graph topologies, i.e., without relying on protocols such as push-pull \cite{Push-Pull}.
Finally, we show that the convergence results hold for the dynamic edge-refinement procedure used in the proposed {\algname} algorithm.

\vspace{.2cm}
\noindent \textbf{Verifying Assumptions for {\algname}.} Recall that in Algorithm~\ref{alg:decentralized-d3gd}, the mixing matrices are generated according to 
${\bm A}^{(k)} = (1-\delta) \widehat{\bm A}^{(k)} + \delta \overline{\bm A}$,
where $\overline{\bm A} \in \mathcal A_{\mathcal G}^{\bar\rho}$. This guarantees strong connectivity for ${\bm A}^{(k)}$ and Dobrushin coefficient property:
\begin{lemma} \label{lem:strong-connectivity}
The mixing matrices generated by
Algorithm~\ref{alg:decentralized-d3gd} satisfy
Assumptions~\ref{ass:strong-connectivity} and
\ref{ass:uniform-block-ergodicity}.
\end{lemma}
\noindent 
Moreover, the updates direction of mixing matrices is bounded:
\begin{lemma}
\label{lem:closed-loop-topology}
Under Assumptions~\ref{ass:bounded-gradient} and \ref{ass:correction-positivity}, suppose $\gamma_{k+1}/\gamma_k\to1$ and $\sum_{k\geq0}\eta_k\gamma_k^2<\infty$.
Then the mixing matrices generated by
Algorithm~\ref{alg:decentralized-d3gd} satisfy
Assumption~\ref{ass:rate-compatible-variation}.
\end{lemma}
\noindent This verifies the conditions for applying Theorem \ref{thm:convergence} to {\algname}.

\subsection{Proof of Theorem~\ref{thm:convergence}}
Define the tracking error for the correction term as
\begin{equation}
    E_c^{k} \triangleq \|\bm c^k-\bm\pi_{\bm A^{(k)}}\|_2^2.
    \label{eq:tracking-error}
\end{equation}
We observe the one-step descent of the objective function.
\begin{lemma}
\label{lem:objective-one-step-descent}
Under the assumptions of Theorem~\ref{thm:convergence}, there exist
constants $C_1,C_2,C_3>0$, independent of $k$, such that
\begin{align}
    F(\Hprm^{k+1})-F(\Hprm^k)
    &\leq-\frac{\gamma_k}{8}
    \|\nabla F(\Hprm^k)\|^2
    +C_1\frac{\eta_k^2}{\gamma_k}
    \notag\\
    &\quad+C_2\gamma_k E_c^k
    +C_3\gamma_k
    \|\bm P_{\bm A^{(k)}}\Prm^k\|_F^2.
    \label{eq:objective-one-step-descent}
\end{align}
\end{lemma}
\noindent The definitions of $C_1,C_2,C_3$ and the proof are given in
Appendix~\ref{app:objective-descent}. 
The proof follows from the analysis of Lemma \ref{lem:generic_instantaneous_energy_descent}. 

Consequently, for every $K\geq1$, summing~\eqref{eq:objective-one-step-descent} and using
$F(\Hprm^K)\geq F_{\inf}$ bounds the weighted sum of $\|\nabla F(\Hprm^k)\|^2$,
\begin{align}
    & \frac18\sum_{k=0}^{K-1}\gamma_k
    \|\nabla F(\Hprm^k)\|^2
    \leq F(\Hprm^0)-F_{\inf}
    +C_1\sum_{k=0}^{K-1}\frac{\eta_k^2}{\gamma_k}
    \notag\\
    &\quad +C_2\sum_{k=0}^{K-1}\gamma_kE_c^k +C_3\sum_{k=0}^{K-1}\gamma_k
    \|\bm P_{\bm A^{(k)}}\Prm^k\|_F^2.
    \label{eq:master-stationarity-bound}
\end{align}
The term associated with $C_1$ captures the graph topology variation, which can be controlled by the choice of $\eta_k$ and $\gamma_k$, suggesting a two-timescale design. Meanwhile, the terms associated with $C_2$, $C_3$ capture the tracking error for the correction term and the consensus error, respectively.
They are further characterized in the following lemmas.
\begin{lemma}
\label{lem:consensus-error-variation}
Under Assumptions~\mbox{\ref{ass:objective-regularity}--\ref{ass:correction-positivity}} and \ref{ass:rate-compatible-variation},
suppose that
\(0<\gamma_k\leq\bar\gamma\) for all \(k\geq0\).  Then there exist constants
\(C_{\gamma},C_{\bm A}>0\), independent of \(k\), such that, with
\(q:=1-\rhomin/8\in(0,1)\),
\begin{align}
    \sum_{k=0}^{K-1}\gamma_k
    \|\bm P_{\bm A^{(k)}}\Prm^k\|_F^2
    &\leq\frac{\gamma_0}{1-q}
    \|\bm P_{\bm A^{(0)}}\Prm^0\|_F^2
    +\frac{C_{\gamma}}{1-q}\sum_{k=0}^{K-1}\gamma_k^3\notag\\
    & +
    \frac{C_{\bm A}C_{\rm topo}^2}{1-q}
    \sum_{k=0}^{K-1}\gamma_k\eta_k^2.
    \label{eq:weighted-consensus-bound}
\end{align}
\end{lemma}
\noindent We notice that the proof relies on the geometric decay property of the projection error and the boundedness of the step sizes and the graph variation, and it yields a bound depending on $\sum_k \gamma_k \eta_k^2$ and $ \sum_k \gamma_k^3$.

\begin{lemma}
\label{lem:correction-tracking}
Under Assumptions~\ref{ass:strong-connectivity} and
\ref{ass:rate-compatible-variation}, there exists $C_{\rm tr}>0$, independent of $K$,
such that, for every $K\geq1$:
\begin{enumerate}[label=(\roman*)]
    \item For {\algnamediema}~\eqref{eq:ema_tracker_update},
    if Assumption~\ref{ass:uniform-block-ergodicity}
    holds, $0<\zeta_k<1$, and
    $\gamma_{k+1}/\zeta_{k+1}\leq\gamma_k/\zeta_k$, then
    \begin{equation}
        \sum_{k=0}^{K-1}\gamma_kE_c^k
        \leq C_{\rm tr}\left[\gamma_0+
        \sum_{k=0}^{K-1}\gamma_k\left(
        \zeta_k^2+\frac{\eta_k^2}{\zeta_k^2}\right)\right].
        \label{eq:ema-weighted-correction-bound}
    \end{equation}
    \item For {\algnamedicol}~\eqref{eq:col-stoc-recur},
    \begin{equation}
        \sum_{k=0}^{K-1}\gamma_kE_c^k
        \leq C_{\rm tr}\left[\gamma_0+
        \sum_{k=0}^{K-1}\gamma_k\eta_k^2\right].
        \label{eq:col-weighted-correction-bound}
    \end{equation}
\end{enumerate}
\end{lemma}
\noindent For {\algnamedicol} that requires a push-pull like protocol relying on column-stochastic matrices, the accumulated correction error is directly controlled by $\sum_k \gamma_k \eta_k^2$; meanwhile for {\algnamediema} that relies only on row-stochastic matrices, the accumulated correction error is controlled by the additional parameter $\zeta_k$. This illustrates a tradeoff between the two schemes. 

\vspace{.2cm}
\begin{proof}[Proof of Theorem~\ref{thm:convergence}]
Combining the above two Lemmas with~\eqref{eq:master-stationarity-bound}, noting that $\sum_{k=0}^{K-1}\gamma_k\eta_k^2\leq\bar\gamma^2\sum_{k=0}^{K-1}(\eta_k^2/\gamma_k)$, and absorbing the fixed coefficients and initial error into $\mathbb C_0$ gives the desired bound on $\min_{0\leq k<K}\|\nabla F(\Hprm^k)\|^2$ as in~\eqref{eq:general-stationarity-convergence}.
\end{proof}

\section{Numerical Experiments}
\label{sec:numerical-experiments}
This section evaluates the efficacy of {\algname} on decentralized neural-network training tasks with synthetic and real data. We benchmark with two variants of the proposed {\algname} algorithm on the correction sequence generation: {\algnamecol} and {\algnameema} (based on the respective {\algnamedicol} and {\algnamediema} algorithms). We compare them against fixed-topology {\algnamedi}~\cite{ACC_paper} and two edge-weight refinement strategies: STL-FW~\cite{le2023refined} and AC-GT~\cite{shah2024adaptive}.

For each experiment, all methods share the same data realization, initial
graph, and initial model. All algorithms adopt the same optimization stepsize
schedule $\gamma_k=\gamma_0/(1+k)^{1/3}$; {\algnamecol} and {\algnameema}
update all incoming-weight rows in parallel per iteration as in
Algorithm~\ref{alg:decentralized-d3gd} with $\eta_k=\eta_0/(1+k)^{2/3}$,
$\eta_0=0.01$, and EMA coefficients $\zeta_k=0.1/(1+k)^{1/3}$. As STL-FW
and AC-GT require doubly stochastic mixing matrices, we treat every directed edge as a bidirectional (undirected) link in the generated directed graphs to initialize the latter algorithms. We track the squared global gradient norm
$\sum_{i=1}^n\|\nabla F(\prm_i^k)\|_2^2$ against iteration $k$ to compare the convergence behavior, while the consensus error is measured by
$\sum_{i=1}^n\|\prm_i^k-\sum_{j=1}^n[\bm\pi_{\bm A^{(k)}}]_j\prm_j^k\|_2^2$
(with $\bm\pi_{\bm A^{(k)}}=\frac{1}{n}\bm 1$ for doubly stochastic baselines).

Note that {\algnamecol}, STL-FW, and AC-GT rely on bidirectional
communication with a slight nuance: {\algnamecol} combines row-stochastic weight refinement with
reverse-direction column-stochastic exchanges in~\eqref{eq:col-stoc-recur},
whereas STL-FW and AC-GT require doubly stochastic mixing matrices over an undirected graph. Comparing {\algnamecol} against STL-FW
and AC-GT therefore benchmarks dynamic directed-graph refinement against
offline label-aware topology design and doubly stochastic gradient tracking
under a comparable bidirectional communication model. In contrast,
{\algnameema} operates natively on the directed graph using row-stochastic
communication alone~\eqref{eq:ema_local_update}; this stricter directed-graph constraint makes it comparable only to {\algnamedi}.

\subsection{Synthetic Data}
\label{subsec:synthetic-data}
We first focus on synthetic data examples. These examples consider the problem of training a $K$ class linear classifier denoted by $\bm\Theta=[\bm\theta_1,\ldots,\bm\theta_K]\in\mathbb R^{d\times K}$. The $i$th component function in \eqref{eq:global_problem} is the nonconvex regularized sigmoid function
\begin{equation}
    f_i(\bm\Theta)=\frac{1}{m_i}\sum_{\ell=1}^{m_i}\sum_{c=1}^{K} \sigma\left(-y_{i\ell,c}\bm x_{i\ell}^{\top}\bm\theta_c\right)+\frac{\lambda}{2}\|\bm\Theta\|_F^2,
    \label{eq:sigmoid-local-objective}
\end{equation}
where $\sigma(a)=(1+\exp(-a))^{-1}$, $\bm y_{i\ell}\in\{0,1\}^K$ is the $\ell$th
one-hot class label vector, and $\bm x_{i\ell}\in\mathbb R^d$ is the $\ell$th feature vector.

We shall evaluate the performance of {\algname} with varying levels of data heterogeneity across agents. For each agent $i$, the local class counts follow a
multinomial distribution with probabilities $\bm p_i$, i.e., each
sample's class index $c_{i\ell}\in\{1,\ldots,K\}$ is drawn from
$\operatorname{Categorical}(\bm p_i)$, and $\bm y_{i\ell}=\bm e_{c_{i\ell}}$
where $\bm e_c\in\mathbb R^K$ is the $c$th canonical basis vector (i.e.,
$y_{i\ell,c}=1$ if $c_{i\ell}=c$ and $0$ otherwise). The class centers, agent class proportions, labels, and features are generated as
\begin{align}
    &\bm\mu_c \sim \mathcal N(\bm 0,\bm I_d),
    c=1,\ldots,K, \notag\\
    & \bm p_i \sim \operatorname{Dir}(\alpha\bm 1_K),
    i=1,\ldots,n, \notag \\
    & c_{i\ell} \sim \operatorname{Categorical}(\bm p_i),
    \quad \bm y_{i\ell}=\bm e_{c_{i\ell}},
    \ell=1,\ldots,m_i, \notag\\
    & \bm x_{i\ell}\mid c_{i\ell}=c
    \sim \mathcal N(\bm\mu_c,\bm I_d),
    \ell=1,\ldots,m_i.
    \label{eq:sigmoid-data-generation}
\end{align}
A smaller $\alpha$ induces a stronger class imbalance and therefore more heterogeneous local objective functions.

In the first setup,
we consider a small-scale setting with $n=20$ agents, problem dimensions of
$K=d=10$, and $m_i=100$. The regularizer is set as $\lambda=10^{-4}$, and we
examine two levels of data heterogeneity, $\alpha\in\{10,0.1\}$, representing
low and high heterogeneity, respectively. To construct the initial mixing
matrix, we sample a directed Erd\H{o}s--R\'{e}nyi graph with edge probability
$0.6$ and resample whenever the realized graph fails to be strongly connected,
until a strongly connected directed topology is obtained. Both the initial
mixing matrix $\widehat{\bm A}^{(0)}$ and the anchor mixing matrix
$\overline{\bm A}=\widehat{\bm A}^{(0)}$ are then constructed via an
in-degree-based Metropolis--Hastings rule. All methods run with full local
batches for $1000$ iterations using $\gamma_0=0.06$ and $\delta=0.2$. STL-FW
uses a regularization parameter of $0.1$ and $5$ Frank--Wolfe rounds to
optimize the mixing matrix prior to the main optimization loop; AC-GT prunes
edges every $5$ iterations with threshold parameter $0.6$, softmax parameter
$1$, and neither pruning warmup nor learning-rate warmup.

\begin{figure}[!t]
    \centering
    \includegraphics[width=0.9\columnwidth]{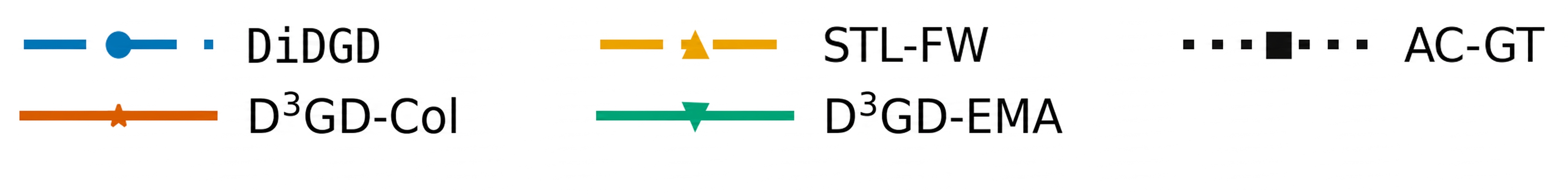}\\[0.2em]
    \includegraphics[width=0.48\columnwidth]{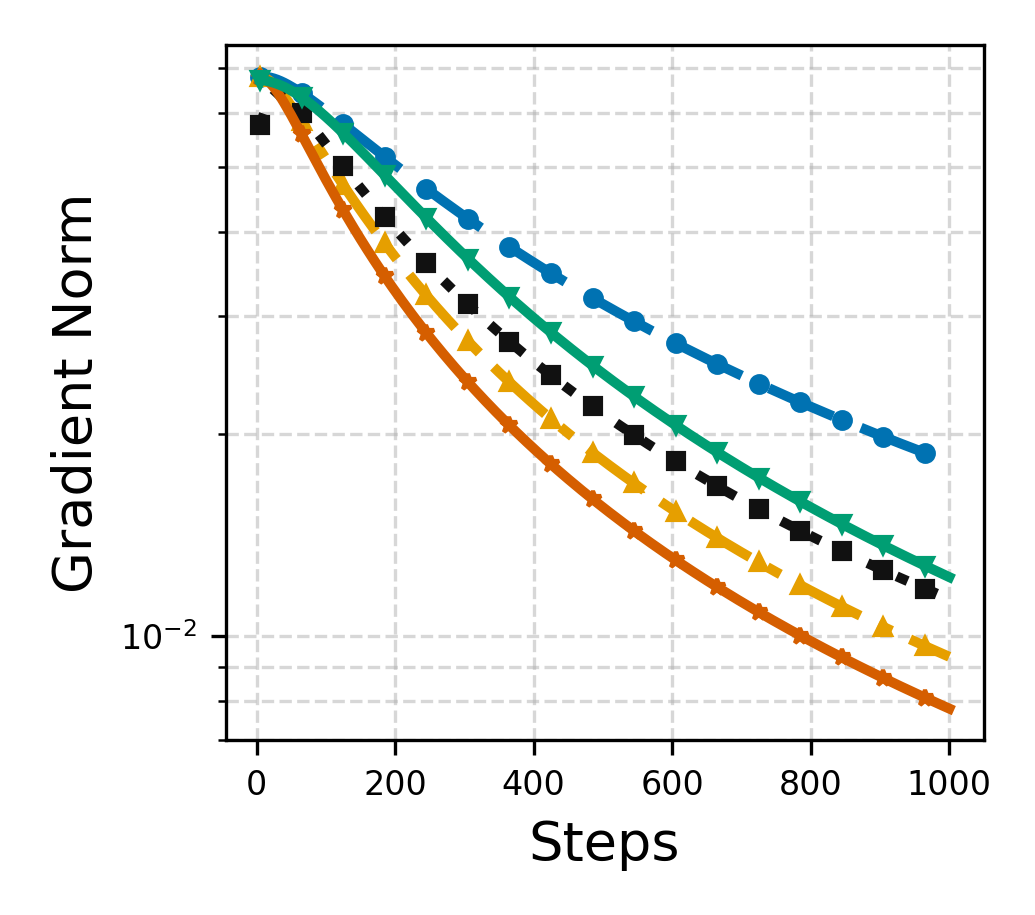}\hfill
    \includegraphics[width=0.48\columnwidth]{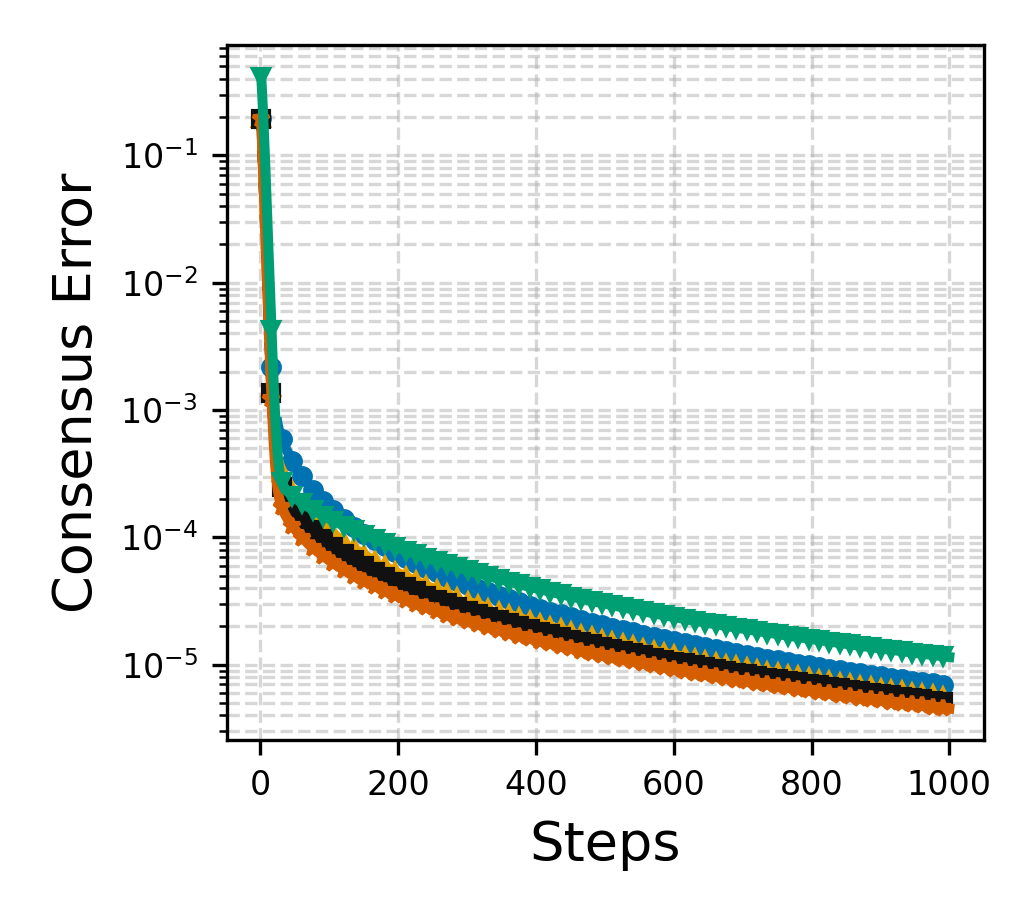}\vspace{-.4cm}
    \caption{Synthetic data experiment ($n=20$) under low heterogeneity ($\alpha=10$). (Left) Squared gradient norm. (Right) Consensus error.}
    \label{fig:sigmoid-low}
\end{figure}

\begin{figure}[!t]
    \centering
    \includegraphics[width=0.9\columnwidth]{fig03.png}\\[0.2em]
    \includegraphics[width=0.48\columnwidth]{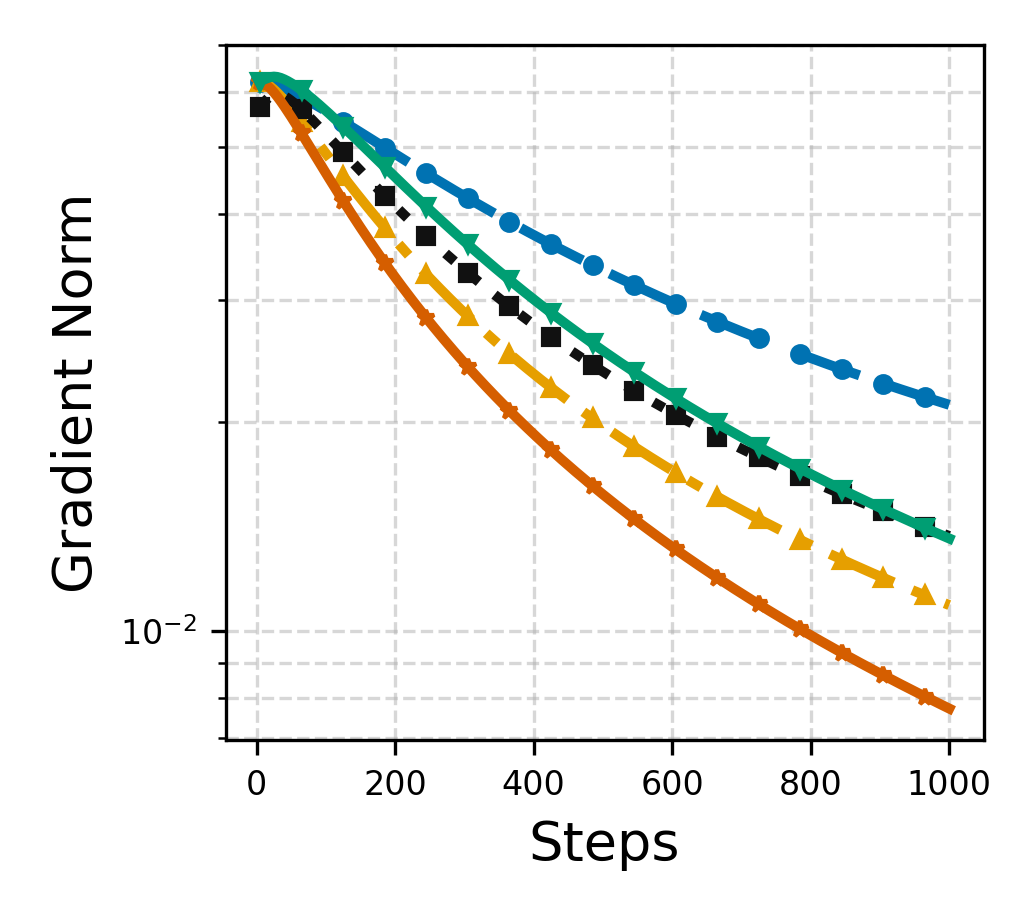}\hfill
    \includegraphics[width=0.48\columnwidth]{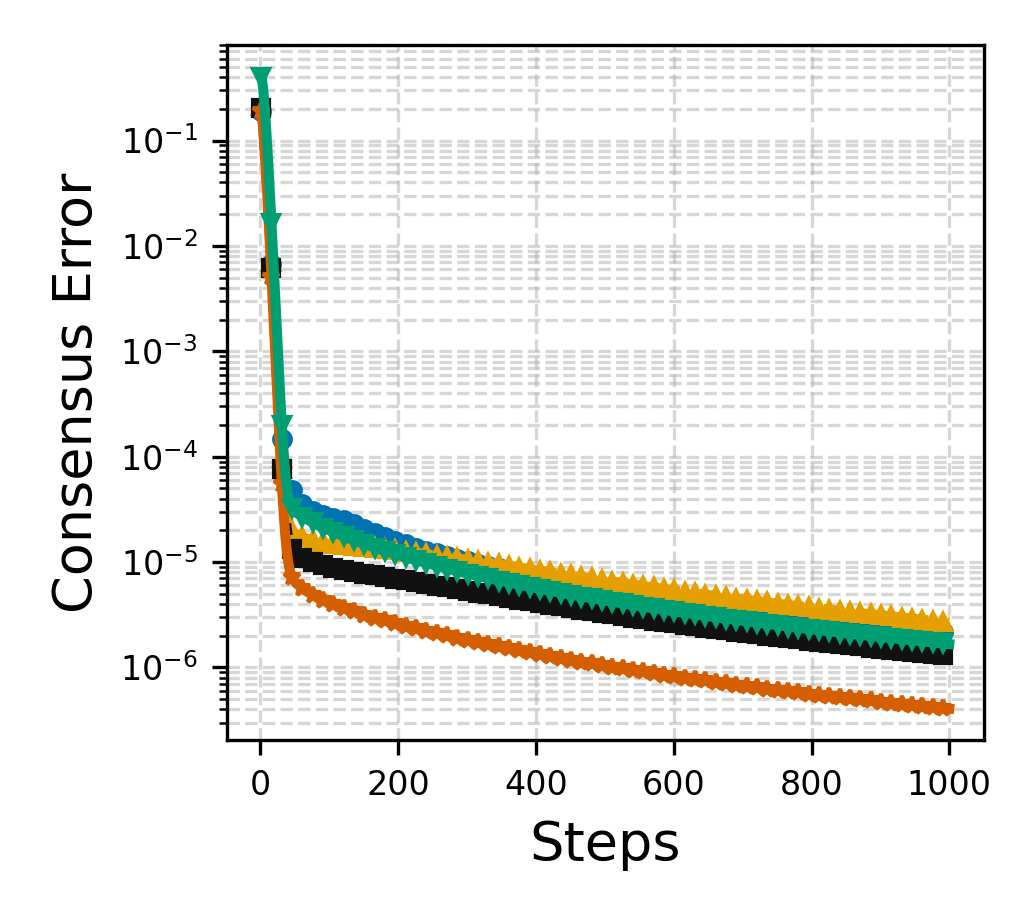}\vspace{-.4cm}
    \caption{Synthetic data experiment ($n=20$) under high heterogeneity ($\alpha=0.1$). (Left) Squared gradient norm. (Right) Consensus error.}
    \label{fig:sigmoid-high}
\end{figure}

Figs.~\ref{fig:sigmoid-low} and~\ref{fig:sigmoid-high} compare the squared
gradient norm and consensus error under low
heterogeneity ($\alpha=10$) and high heterogeneity ($\alpha=0.1$),
respectively. Under low heterogeneity (Fig.~\ref{fig:sigmoid-low}), 
we observe that all methods converge at comparable rates in both gradient norm (around
$10^{-2}$) and consensus error (around $10^{-5}$). {\algnamecol} and {\algnameema} attain slightly
lower gradient norms than static {\algnamedi}, STL-FW, and AC-GT, while
{\algnamecol} also maintains the smallest consensus error. Under high
heterogeneity (Fig.~\ref{fig:sigmoid-high}), 
stronger class imbalance causes static {\algnamedi} and AC-GT to degrade
noticeably, with both stalling above $10^{-2}$ in gradient norm after
$1000$ iterations. The advantage of {\algname}-based dynamic edge
refinement becomes more pronounced: {\algnamecol} still drives
the gradient norm below $10^{-2}$ while widening its margin over static
{\algnamedi}, AC-GT, and STL-FW, and simultaneously attains the lowest
consensus error throughout the run, approaching $10^{-6}$. Relying solely on
row-stochastic directed communication, {\algnameema} likewise achieves a
clear gain in gradient norm over static {\algnamedi} and AC-GT. Contrasting
Figs.~\ref{fig:sigmoid-low} and~\ref{fig:sigmoid-high} confirms that {\algname}
effectively exploits local data heterogeneity through its coupled disagreement
and corrected-gradient refinement criterion in
Section~\ref{sec:edge-refinement}.

\begin{figure}[!t]
    \centering
    \includegraphics[width=0.9\columnwidth]{fig03.png}\\[0.2em]
    \includegraphics[width=0.48\columnwidth]{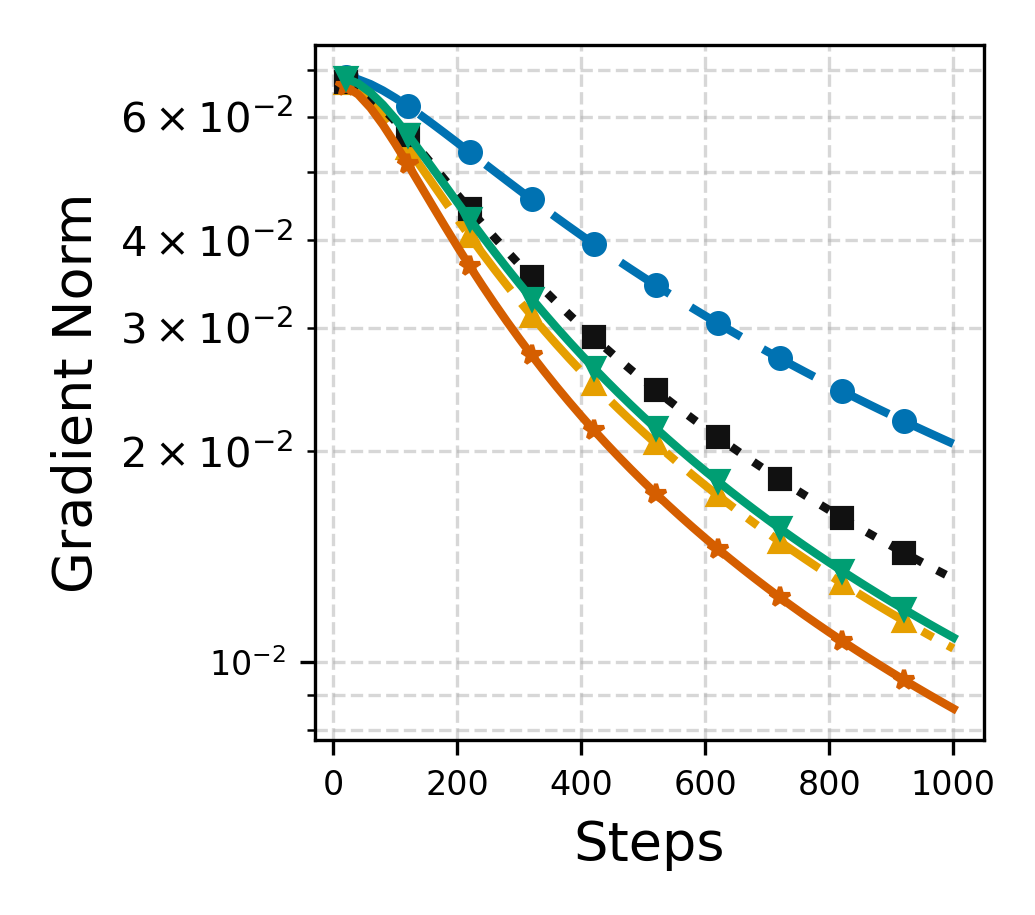}\hfill
    \includegraphics[width=0.48\columnwidth]{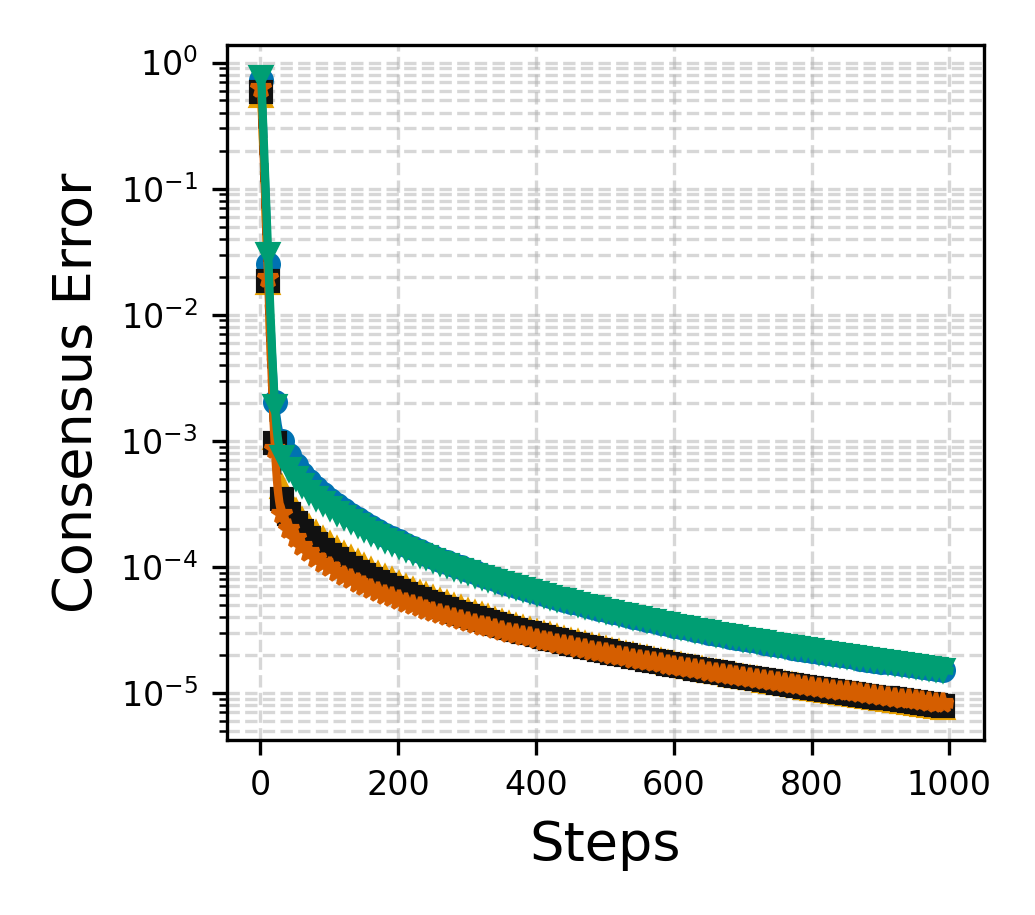}\vspace{-.4cm}
    \caption{Synthetic data experiment on $n=100$-agent directed graph. (Left) Squared gradient norm. (Right) Consensus error.}
    \label{fig:large-scale-results}
\end{figure}

In the second setup, we evaluate the algorithm's scalability by considering a larger network with $n=100$ agents over a directed
Erd\H{o}s--R\'{e}nyi graph with edge probability $0.1$. Unlike the previous setting, here we
enforce a substantially sparser mixing matrix $\overline{\bm A}$, restricting it to a minimal strongly connected subgraph of only $145$
non-self edges (with Metropolis--Hastings weights). In this group, AC-GT prunes every $5$ iterations with a threshold only $0.2$ and a softmax parameter $1$.
Fig.~\ref{fig:large-scale-results} shows the experiment result. In the left panel, {\algnamecol} achieves the lowest gradient norm across most of the run and finishes below $10^{-2}$, outperforming {\algnamedi}, AC-GT, and STL-FW, while
{\algnameema} substantially improves over {\algnamedi} and AC-GT and tracks
STL-FW closely. In the right panel, {\algnamecol}, STL-FW, and AC-GT maintain lower consensus error than {\algnamedi}, with
{\algnamecol} attaining the smallest disagreement.

\subsection{Real Data: MNIST Classification}
\label{subsec:real-data-mnist}
We consider a classification task on the MNIST dataset using a ten-output LeNet-style network~\cite{lecun1998gradient} with Group Normalization~\cite{wu2018group} ($d=44{,}470$ parameters; two convolutional layers and three fully connected layers). Instead of applying dynamic edge refinement on the deterministic {\algnamedi} algorithm described in Section \ref{sec:problem}, we consider a slight extension to the stochastic setting, where each agent performs mini-batch SGD updates and the edge refinement in Algorithm \ref{alg:decentralized-d3gd} is applied using the minibatch stochastic gradients.

\begin{figure}[!t]
    \centering
    \includegraphics[width=0.9\columnwidth]{fig03.png}\\[0.2em]
    \includegraphics[width=0.48\columnwidth]{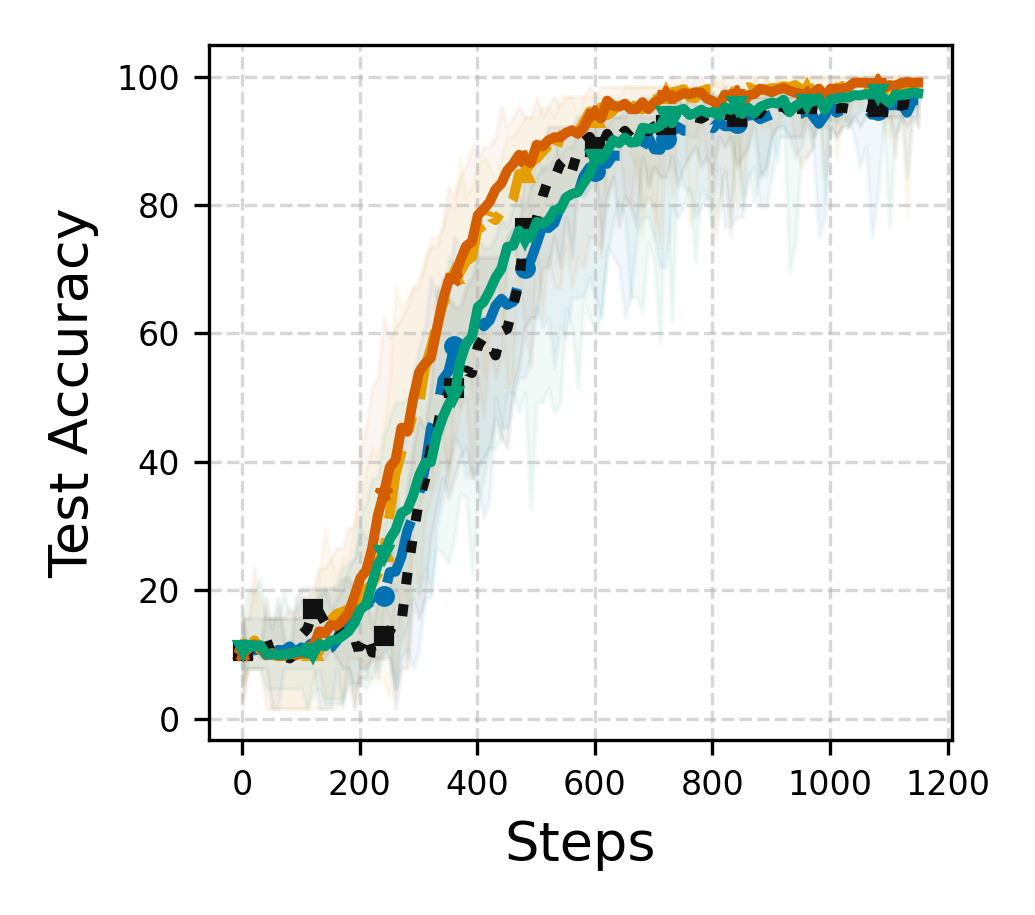}\hfill
    \includegraphics[width=0.48\columnwidth]{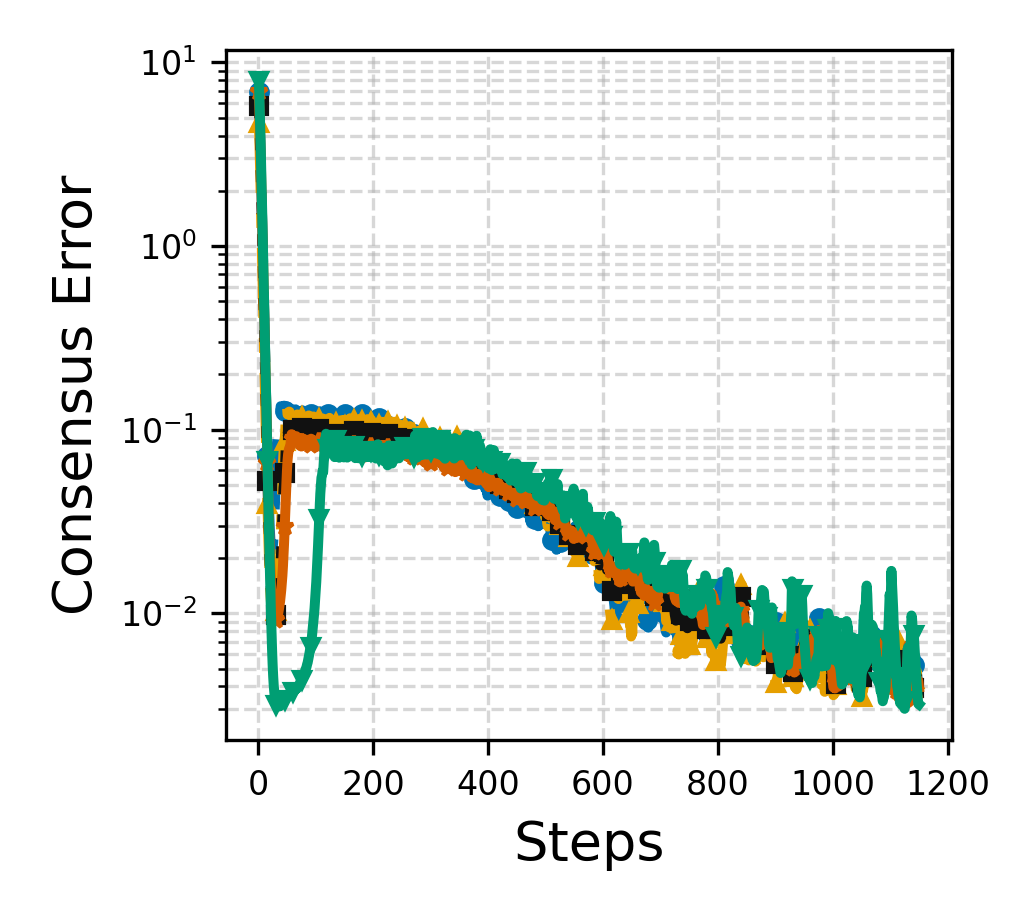}
    \caption{MNIST data experiment ($n=20$, $\alpha=0.1$). (Left) Test accuracy. (Right) Consensus error.}\vspace{-.4cm}
    \label{fig:mnist-results}
\end{figure}

The $60{,}000$ training samples in the MNIST dataset are split equally across $n=20$ agents ($3{,}000$ each) with heterogeneous class distributions generated by symmetric Dirichlet allocation ($\alpha=0.1$). The minibatch size is set to $128$ for each agent and the algorithm is run for $50$ epochs ($23$ steps per epoch, $1150$ iterations in total). The agents are distributed on 
a connected random geometric graph of radius $0.6$. We set $\gamma_0=0.1$ and $\delta=0.1$; STL-FW uses regularization $0.1$
with five Frank--Wolfe rounds, and AC-GT prunes every $5$ steps with threshold
$0.72$ and softmax parameter $10$.
Fig.~\ref{fig:mnist-results} shows the experiment results. In the left panel,
{\algnamecol} reaches high test accuracy with noticeably fewer iterations than any other method during the training phase and
finishes near $99\%$, while {\algnameema} also converges steadily to
comparable final accuracy. In the right panel, all methods
reduce consensus error to similar late-stage levels despite mini-batch
gradient noise under label skew, with residual fluctuations shrinking as the
stepsize $\gamma_k$ decays.

\section{Conclusions}
This paper proposed a dynamic edge refinement framework, {\algname}, for decentralized optimization, which adaptively adjusts the communication topology to accelerate convergence. 
The proposed algorithm admits a decentralized and online implementation that allows each agent to update its local variables and refine its communication edges based on local information, without requiring global coordination. We derived convergence guarantees on the algorithm and demonstrated its effectiveness via numerical experiments.

\appendices

\section{Missing Proofs for Section~\ref{sec:edge-refinement}}
\label{app:section-iii}
\label{app:descent-consensus}
\label{app:surrogate-refinement}

This appendix proves the Perron perturbation bound
(Lemma~\ref{lem:perron-perturbation}), the one-step potential bound
(Lemma~\ref{lem:generic_instantaneous_energy_descent}), the surrogate
majorization bound (Lemma~\ref{lem:surrogate-error-rate}), and the
projected-refinement descent result
(Lemma~\ref{prop:frozen-Perron-first-order}) of
Section~\ref{sec:edge-refinement}.

Throughout this appendix, recall that
$\bm P_{\bm A}=\bm I-\bm1\bm\pi_{\bm A}^\top$,
$\bm H^k=(n\operatorname{Diag}(\bm c^k))^{-1}\nabla\bm f(\Prm^k)$,
$\Hprm^k=\bm\pi_{\bm A^{(k)}}^\top\Prm^k$, and
$E_c^k=\|\bm c^k-\bm\pi_{\bm A^{(k)}}\|_2^2$.
We take $L>0$ and $0<\cmin\leq1$ without loss of generality.
Recall from~\eqref{eq:gamma bar} that the stepsize $\gamma_k$ satisfies
\begin{equation}
 \gamma_k\leq\bar\gamma:=\min\left\{
 \frac{\rhomin\cmin}{8\sqrt6L},
 \frac{1}{8L},
 \frac{\cmin^2\rhomin^2}{576L^2}
 \right\}.
 \label{eq:appendix-common-stepsize}
\end{equation}

\subsection{Proof of
Lemma~\ref{lem:perron-perturbation}}
\label{app:perron-perturbation}

\begin{proof}
Let $\kappa(\bm A)$ denote the condition number $\kappa_6$ reviewed
in~\cite{CHO2001137}, which satisfies
\begin{align*}
    \|\bm\pi_{\bm A}-\bm\pi_{\bm A'}\|_1
    &\leq\kappa(\bm A)\|\bm A-\bm A'\|_\infty,\\
    \kappa(\bm A)
    &\leq\frac{n}{\min_{i\geq2}|1-\lambda_i(\bm A)|}.
\end{align*}
Since $\bm A\in\mathcal A_{\mathcal G}^{\rhomin}$,
$|\lambda_i(\bm A)|\leq1-\rhomin$ for $i\geq2$, and hence
$\kappa(\bm A)\leq n/\rhomin$.
Using $\|\bm x\|_2\leq\|\bm x\|_1$ and
$\|\bm M\|_\infty\leq\sqrt n\|\bm M\|_F$ yields~\eqref{eq:perron-perturbation}.
\end{proof}

\subsection{Proof of
Lemma~\ref{lem:generic_instantaneous_energy_descent}}
\label{app:generic_instantaneous_energy_descent}

\begin{proof}
Fix $k$ and $\bm A\in\mathcal A_{\mathcal G}^{\rhomin}$, and let
$\Delta\bm A:=\bm A-\bm A^{(k)}$.

\smallskip\noindent\textbf{Step 1 (Objective descent under a change of weights):}
Define
\[
 \bm d:=(\bm\pi_{\bm A}-\bm\pi_{\bm A^{(k)}})^\top\Prm^k,
 \qquad
 \bm e:=\bm\pi_{\bm A}^\top\bm H^k-\nabla F(\Hprm^k).
\]
By Perron invariance $\bm\pi_{\bm A}^\top\bm A=\bm\pi_{\bm A}^\top$,
\begin{equation}
 \bm\pi_{\bm A}^\top\Prm_k^+(\bm A)
 =\Hprm^k-\gamma_k\nabla F(\Hprm^k)
   +\bm d-\gamma_k\bm e.
 \label{eq:pf-perturbed-descent}
\end{equation}
By Lemma~\ref{lem:perron-perturbation} and boundedness of $\Prm^k$,
$\|\bm d\|\leq(n^2C_\theta/\rhomin)\|\Delta\bm A\|_F$.
Using $(\bm c^k)^\top\bm H^k=n^{-1}\sum_{i=1}^n\nabla f_i(\prm_i^k)$, we have
\begin{align*}
 \bm e
 &=(\bm\pi_{\bm A}-\bm c^k)^\top\bm H^k
   +\frac1n\sum_{i=1}^n
 \bigl[\nabla f_i(\prm_i^k)-\nabla f_i(\Hprm^k)\bigr].
\end{align*}
Bounding the first term via $\bm\pi_{\bm A}-\bm c^k=(\bm\pi_{\bm A}-\bm\pi_{\bm A^{(k)}})+(\bm\pi_{\bm A^{(k)}}-\bm c^k)$, Lemma~\ref{lem:perron-perturbation}, and $E_c^k$, and the second term via $L$-smoothness,
\begin{align}
 \|\bm e\|^2
 &\leq\frac{4G^2n^2}{\cmin^2\rhomin^2}
       \|\Delta\bm A\|_F^2
       +\frac{4G^2}{n\cmin^2}E_c^k
       +\frac{2L^2}{n}\|\bm P_{\bm A^{(k)}}\Prm^k\|_F^2.
 \label{eq:pf-direction-error}
\end{align}
Applying $L$-smoothness of $F$ to~\eqref{eq:pf-perturbed-descent} and using
Young's inequality with $\gamma_k\leq1/(8L)$ yields
\begin{align*}
 &F(\bm\pi_{\bm A}^\top\Prm_k^+(\bm A))-F(\Hprm^k)\\
 &\quad\leq-\frac{\gamma_k}{8}\|\nabla F(\Hprm^k)\|^2
 +\left(\frac2{\gamma_k}+L\right)\|\bm d\|^2
 +\frac{3\gamma_k}{4}\|\bm e\|^2.
\end{align*}
Substituting the bounds on $\|\bm d\|$ and $\|\bm e\|^2$ gives
\begin{align}
 &F(\bm\pi_{\bm A}^\top\Prm_k^+(\bm A))-F(\Hprm^k)
 \notag\\
 &\quad\leq-\frac{\gamma_k}{8}\|\nabla F(\Hprm^k)\|^2
 +\frac{3G^2\gamma_k}{n\cmin^2}E_c^k
 +\frac{3L^2\gamma_k}{2n}\|\bm P_{\bm A^{(k)}}\Prm^k\|_F^2
 \notag\\
 &\qquad+\left[\left(\frac2{\gamma_k}+L\right)
 \frac{n^4C_\theta^2}{\rhomin^2}
 +\frac{3G^2n^2\gamma_k}{\cmin^2\rhomin^2}\right]
 \|\Delta\bm A\|_F^2.
 \label{eq:pf-F-part-final}
\end{align}

\smallskip\noindent\textbf{Step 2 (Consensus contribution):}
In the expansion~\eqref{eq:prospective_consensus_expansion} of
$\|\bm P_{\bm A}\Prm_k^+(\bm A)\|_F^2$, decompose the mixing term around
$\bm A^{(k)}$ as
\begin{align}
 (\bm A-\bm1\bm\pi_{\bm A}^\top)\Prm^k
 &=\bm A^{(k)}\bm P_{\bm A^{(k)}}\Prm^k
   +\Delta\bm A\bm P_{\bm A^{(k)}}\Prm^k \notag\\
 &\quad-\bm1(\bm\pi_{\bm A}-\bm\pi_{\bm A^{(k)}})^\top\Prm^k.
 \label{eq:pf-mixing-decomposition}
\end{align}
Bounding $\|(\bm A-\bm1\bm\pi_{\bm A}^\top)\Prm^k\|_F^2$ via Young's inequality
with parameter $\rhomin/4$ and Lemma~\ref{lem:perron-perturbation}, and bounding
$\gamma_k^2\|\bm P_{\bm A}\bm H^k\|_F^2$ via
Assumptions~\ref{ass:objective-regularity}--\ref{ass:correction-positivity}
with $\gamma_k\leq\rhomin\cmin/(8\sqrt6L)$, gives
\begin{align}
 &\|\bm P_{\bm A}\Prm_k^+(\bm A)\|_F^2
 \notag\\
 &\quad\leq\left(1-\frac{\rhomin}{4}\right)\|\bm P_{\bm A^{(k)}}\Prm^k\|_F^2
 \notag\\
 &\qquad+\frac{24n\gamma_k^2}{\cmin^2\rhomin}
  \bigl(\|\nabla F(\Hprm^k)\|^2+\varsigma^2\bigr)
 \notag\\
 &\qquad+\left(1+\frac4{\rhomin}\right)
 \left(1+\frac{n^{5/2}}{\rhomin}\right)^2
 nC_\theta^2\|\Delta\bm A\|_F^2
 \notag\\
 &\qquad-2\gamma_k\bigl\langle
  (\bm A-\bm1\bm\pi_{\bm A}^\top)\Prm^k,\,
  \bm P_{\bm A}\bm H^k\bigr\rangle.
 \label{eq:pf-consensus-final}
\end{align}
Using $(\bm A-\bm1\bm\pi_{\bm A}^\top)\Prm^k
=\bm P_{\bm A}\Prm_k^+(\bm A)+\gamma_k\bm P_{\bm A}\bm H^k$ and Young's
inequality, the cross term satisfies
\begin{align*}
 &-2\gamma_k\bigl\langle
  (\bm A-\bm1\bm\pi_{\bm A}^\top)\Prm^k,\,
  \bm P_{\bm A}\bm H^k\bigr\rangle\\
 &\quad\leq2\gamma_k\|\bm P_{\bm A}\Prm_k^+(\bm A)\|_F^2
  +(\gamma_k+2\gamma_k^3)\|\bm P_{\bm A}\bm H^k\|_F^2,
\end{align*}
where $\|\bm P_{\bm A}\bm H^k\|_F\leq G/\cmin$.

\smallskip\noindent\textbf{Step 3 (Combining the two estimates):}
Multiply~\eqref{eq:pf-consensus-final} by ${\tt a}=3L^2/(2n\rhomin)$,
subtract ${\tt a}\|\bm P_{\bm A^{(k)}}\Prm^k\|_F^2$, and
add~\eqref{eq:pf-F-part-final}.
Since $36L^2\gamma_k^2/(\cmin^2\rhomin^2)\leq\gamma_k/16$ by
\eqref{eq:appendix-common-stepsize}, the positive gradient term is absorbed,
yielding~\eqref{eq:generic_instantaneous_energy_descent} with
$c_0=1/16$, $c_1=3L^2/(n\rhomin)$, and
\begin{align}
 c_{2,k}
 &=\left(\frac2{\gamma_k}+L\right)
   \frac{n^4C_\theta^2}{\rhomin^2}
   +\frac{3G^2n^2\gamma_k}{\cmin^2\rhomin^2}
 \notag\\
 &\quad+\frac{3L^2C_\theta^2}{2\rhomin}
 \left(1+\frac4{\rhomin}\right)
 \left(1+\frac{n^{5/2}}{\rhomin}\right)^2,
 \label{eq:pf-c2}\\
 \mathcal R_k
 &=\frac{3G^2\gamma_k}{n\cmin^2}E_c^k
 +\frac{36L^2\gamma_k^2\varsigma^2}{\rhomin^2\cmin^2}
 \notag\\
 &\quad+\frac{3L^2(\gamma_k+2\gamma_k^3)G^2}
 {2n\rhomin\cmin^2}
 -\frac{3L^2}{8n}(1-4\gamma_k)\|\bm P_{\bm A^{(k)}}\Prm^k\|_F^2.
 \label{eq:explicit-Rk}
\end{align}
Since $\mathcal R_k$ depends only on the current state and stepsize, it is
independent of $\bm A$.
\end{proof}

\subsection{Proof of
Lemma~\ref{lem:surrogate-error-rate}}
\label{app:J-majorization}

\begin{proof}
Fix $k$ and $\bm A\in\mathcal A_{\mathcal G}^{\rhomin}$, and write
$\Delta\bm\pi:=\bm\pi_{\bm A}-\bm\pi_{\bm A^{(k)}}$ and
$r:=\|\bm A-\bm A^{(k)}\|_F$.

\smallskip\noindent\textbf{Step 1 (Isolating the effect of Perron variation):}
Row stochasticity ($\bm A\bm1=\bm1$) and $\Delta\bm\pi^\top\bm1=0$ imply
\begin{align*}
 (\bm A-\bm1\bm\pi_{\bm A}^\top)\Prm^k
 &=\bm A\bm P_{\bm A^{(k)}}\Prm^k-\bm1\Delta\bm\pi^\top\Prm^k,\\
 \bm P_{\bm A}\bm H^k
 &=\bm P_{\bm A^{(k)}}\bm H^k-\bm1\Delta\bm\pi^\top\bm H^k.
\end{align*}
Substituting these identities into $J_k(\bm A;\bm c^k)$,
$\hat J_k(\bm A;\bm c^k)$ gives
\begin{align}
 &J_k(\bm A;\bm c^k)-\hat J_k(\bm A;\bm c^k)
 \notag\\
 &\quad=-2\bigl\langle\bm A\bm P_{\bm A^{(k)}}\Prm^k,\,
   \bm1\Delta\bm\pi^\top(\Prm^k-\gamma_k\bm H^k)\bigr\rangle
 \notag\\
 &\qquad+2\gamma_k\bigl\langle\bm1\Delta\bm\pi^\top\Prm^k,\,
   \bm P_{\bm A^{(k)}}\bm H^k\bigr\rangle
 \notag\\
 &\qquad+\bigl\langle\bm1\Delta\bm\pi^\top\Prm^k,\,
   \bm1\Delta\bm\pi^\top(\Prm^k-2\gamma_k\bm H^k)\bigr\rangle.
 \label{eq:J-exact-discrepancy}
\end{align}
Since $\Delta\bm\pi^\top=\Delta\bm\pi^\top\bm P_{\bm A^{(k)}}$,
Lemma~\ref{lem:perron-perturbation} yields
\[
\begin{split}
 \|\bm1\Delta\bm\pi^\top\Prm^k\|_F
 \leq\frac{n^2}{\rhomin}\|\bm P_{\bm A^{(k)}}\Prm^k\|_F\,r,
 \\
 \|\bm1\Delta\bm\pi^\top\bm H^k\|_F
 \leq\frac{n^2}{\rhomin}\|\bm P_{\bm A^{(k)}}\bm H^k\|_F\,r.
\end{split}
\]

\smallskip\noindent\textbf{Step 2 (Linear and quadratic discrepancy bounds):}
Split $\bm A\bm P_{\bm A^{(k)}}\Prm^k
=\bm A^{(k)}\bm P_{\bm A^{(k)}}\Prm^k+(\bm A-\bm A^{(k)})\bm P_{\bm A^{(k)}}\Prm^k$
in~\eqref{eq:J-exact-discrepancy}. The terms involving
$\bm A^{(k)}\bm P_{\bm A^{(k)}}\Prm^k$ and
$\langle\bm1\Delta\bm\pi^\top\Prm^k,\bm P_{\bm A^{(k)}}\bm H^k\rangle$ are
bounded by $2\epsilon_k r$, with $\epsilon_k$ defined
in~\eqref{eq:J-Sk-definition}, while the remaining terms are quadratic in $r$.
By Cauchy--Schwarz,
\begin{align}
 |J_k-\hat J_k|
 &\leq2\epsilon_k r
 +\Biggl[\left(\frac{2n^2}{\rhomin}
                  +\frac{n^4}{\rhomin^2}\right)\|\bm P_{\bm A^{(k)}}\Prm^k\|_F^2
 \notag\\
 &+\left(\frac{2n^2}{\rhomin}
                  +\frac{2n^4}{\rhomin^2}\right)
 \gamma_k\|\bm P_{\bm A^{(k)}}\Prm^k\|_F\|\bm P_{\bm A^{(k)}}\bm H^k\|_F\Biggr]r^2
 \notag\\
 &=:2\epsilon_k r+Q_k r^2.
 \label{eq:J-linear-quadratic-bound}
\end{align}
Using $2\epsilon_k r\leq\epsilon_k^2+r^2$ proves~\eqref{eq:J-total-majorization}
whenever $\overline Q\geq1+Q_k$. The uniform bounds
$\|\bm P_{\bm A^{(k)}}\Prm^k\|_F\leq nC_\theta$,
$\|\bm P_{\bm A^{(k)}}\bm H^k\|_F\leq G/\cmin$, and $\gamma_k\leq\bar\gamma$
yield
\begin{equation}
 \overline Q=2+
 \frac{n^4(2\rhomin+n^2)C_\theta^2}{\rhomin^2}
 +\frac{2\bar\gamma n^3(\rhomin+n^2)GC_\theta}
 {\rhomin^2\cmin}.
 \label{eq:J-Qk-uniform-bound}
\end{equation}

\smallskip\noindent\textbf{Step 3 (Pointwise consensus estimate):}
To bound the consensus terms in $\epsilon_k$, we next derive a pointwise
consensus estimate valid for all $k\geq0$ without imposing a rate on the
mixing-matrix increments. In~\eqref{eq:pf-mixing-decomposition},
Lemma~\ref{lem:perron-perturbation}, $\|\Prm^k\|_F\leq\sqrt n C_\theta$, and
$\|\bm P_{\bm A^{(k)}}\Prm^k\|_F\leq nC_\theta$ bound the perturbation part
$\bm E_k:=(\bm A-\bm1\bm\pi_{\bm A}^\top)\Prm^k
-\bm A^{(k)}\bm P_{\bm A^{(k)}}\Prm^k$ by
\[
 \|\bm E_k\|_F\leq nC_\theta
 \left(1+\frac{n^{3/2}}{\rhomin}\right)
 \|\bm A-\bm A^{(k)}\|_F.
\]
Bounding $\|(\bm A-\bm1\bm\pi_{\bm A}^\top)\Prm^k\|_F^2$ via Young's inequality
with parameter $\rhomin/16$ and $\|\bm A^{(k)}\|_2\leq\sqrt n$, and choosing
$\alpha:=\rhomin/[8n(1+\rhomin/16)]$ for the cross term in
\eqref{eq:pf-consensus-final} together with
$\|\bm P_{\bm A}\bm H^k\|_F\leq G/\cmin$, yields
\begin{align*}
 &-2\gamma_k\bigl\langle
  (\bm A-\bm1\bm\pi_{\bm A}^\top)\Prm^k,\,
  \bm P_{\bm A}\bm H^k\bigr\rangle\\
 &\quad\leq\frac{\rhomin}{8}\|\bm P_{\bm A^{(k)}}\Prm^k\|_F^2
 +\frac{n(8+\rhomin/2)G^2}{\cmin^2\rhomin}\gamma_k^2\\
 &\qquad+\frac{2nC_\theta^2(\rhomin+n^{3/2})^2}{\rhomin^2}
 \|\bm A-\bm A^{(k)}\|_F^2.
\end{align*}
Substituting this bound into~\eqref{eq:pf-consensus-final} and using
$\|\nabla F(\Hprm^k)\|\leq G$ gives
\begin{align}
 \|\bm P_{\bm A}\Prm_k^+(\bm A)\|_F^2
 &\leq q\|\bm P_{\bm A^{(k)}}\Prm^k\|_F^2+C_\gamma\gamma_k^2
 +C_{\bm A}\|\bm A-\bm A^{(k)}\|_F^2,
 \label{eq:J-consensus-one-step-variation}
\end{align}
where $q:=1-\rhomin/8\in(0,1)$ and
\begin{align*}
 C_\gamma
 &:=\frac{n[(32+\rhomin/2)G^2+24\varsigma^2]}
 {\cmin^2\rhomin},\\
 C_{\bm A}
 &:=\frac{nC_\theta^2}{\rhomin^3}
 (\rhomin+4)(\rhomin+n^{5/2})^2
 +\frac{2nC_\theta^2}{\rhomin^2}(\rhomin+n^{3/2})^2.
\end{align*}
Setting $\bm A=\bm A^{(k+1)}$ in~\eqref{eq:J-consensus-one-step-variation} and
iterating yields
\begin{align}
 \|\bm P_{\bm A^{(k)}}\Prm^k\|_F^2
 &\leq q^k\|\bm P_{\bm A^{(0)}}\Prm^0\|_F^2
 +C_\gamma\sum_{t=0}^{k-1}q^{k-1-t}\gamma_t^2
 \notag\\
 &\quad+C_{\bm A}\sum_{t=0}^{k-1}q^{k-1-t}
 \|\bm A^{(t+1)}-\bm A^{(t)}\|_F^2.
 \label{eq:J-consensus-variation-bound}
\end{align}

\smallskip\noindent\textbf{Step 4 (Decay of the additive error):}
Since $\|\bm A^{(k)}\|_2\leq\sqrt n$ and
$\|\bm P_{\bm A^{(k)}}\bm H^k\|_F\leq G/\cmin$,
\begin{equation}
 \epsilon_k\leq\frac{n^2}{\rhomin}
 \left[\sqrt n\,\|\bm P_{\bm A^{(k)}}\Prm^k\|_F^2+
 \frac{(\sqrt n+1)G}{\cmin}\gamma_k\|\bm P_{\bm A^{(k)}}\Prm^k\|_F\right].
 \label{eq:J-Sk-upper-bound}
\end{equation}
Using
$2\gamma_k\|\bm P_{\bm A^{(k)}}\Prm^k\|_F
\leq\gamma_k^2+\|\bm P_{\bm A^{(k)}}\Prm^k\|_F^2$
and~\eqref{eq:J-consensus-variation-bound} gives, for a constant $C$
independent of $k$,
\begin{align*}
 \epsilon_k
 &\leq C\bigl(q^k\|\bm P_{\bm A^{(0)}}\Prm^0\|_F^2+\gamma_k^2\bigr)\\
 &\quad+C\sum_{s=0}^{k-1}q^{k-1-s}\Bigl(
 \gamma_s^2+\|\bm A^{(s+1)}-\bm A^{(s)}\|_F^2
 \Bigr).
\end{align*}
For $k\geq1$, the $s=0$ and $s=k-1$ summands absorb
$q^k\|\bm P_{\bm A^{(0)}}\Prm^0\|_F^2$ and $\gamma_k^2$, respectively, giving
\begin{equation}
 \epsilon_k=\mathcal O\!\left(
 \sum_{s=0}^{k-1}q^{k-1-s}
 (\gamma_s^2+\|\bm A^{(s+1)}-\bm A^{(s)}\|_F^2)\right).
 \label{eq:J-Sk-sharp-convolution}
\end{equation}
Squaring~\eqref{eq:J-Sk-sharp-convolution} proves~\eqref{eq:J-epsilon-convolution}.
\end{proof}

\subsection{Proof of
Lemma~\ref{prop:frozen-Perron-first-order}}
\label{app:J-first-order-consistency}

\begin{proof}
Let $\Delta\bm A:=\bm A^{(k+1)}-\bm A^{(k)}
=(1-\delta)(\widehat{\bm A}^{(k+1)}-\widehat{\bm A}^{(k)})$.
The projection inequality for~\eqref{eq:global-edge-projected-gradient} at
$\widehat{\bm A}^{(k)}$ gives
\[
 \left\langle\nabla_{\bm A}\hat J_k(\bm A^{(k)};\bm c^k),\,
 \Delta\bm A\right\rangle
 \leq-\frac{\|\Delta\bm A\|_F^2}{\eta_k(1-\delta)}.
\]
Since $\hat J_k$ is quadratic in $\bm A$, its exact increment is this
first-order term plus $\|\Delta\bm A\Prm^k\|_F^2$, so
\begin{align}
 &\hat J_k(\bm A^{(k+1)};\bm c^k)
 -\hat J_k(\bm A^{(k)};\bm c^k)
 \notag\\
 &\quad\leq-\left(\frac{1}{\eta_k(1-\delta)}
 -\|\Prm^k\|_2^2\right)\|\Delta\bm A\|_F^2.
 \label{eq:J-frozen-complete-step-bound}
\end{align}
Using $J_k(\bm A^{(k)};\bm c^k)=\hat J_k(\bm A^{(k)};\bm c^k)$ and
applying~\eqref{eq:J-total-majorization} at $\bm A^{(k+1)}$ yields
\begin{align*}
 &J_k(\bm A^{(k+1)};\bm c^k)
 +\frac{c_{2,k}}{c_1\gamma_k}\|\Delta\bm A\|_F^2
 -J_k(\bm A^{(k)};\bm c^k)\\
 &\quad\leq\epsilon_k^2-
 \left(\frac{1}{\eta_k(1-\delta)}-\|\Prm^k\|_2^2
 -\overline Q-\frac{c_{2,k}}{c_1\gamma_k}\right)
 \|\Delta\bm A\|_F^2,
\end{align*}
which is negative under~\eqref{eq:J-strict-objective-descent-condition},
proving~\eqref{eq:J-strict-objective-descent}.
\end{proof}

\section{Missing Proofs for Section~\ref{sec:convergence-lemmas}}
\label{app:section-iv}

This appendix verifies Lemmas~\ref{lem:strong-connectivity}
and~\ref{lem:closed-loop-topology}, and establishes the descent, consensus, and
correction-tracking bounds (Lemmas~\ref{lem:objective-one-step-descent}--%
\ref{lem:correction-tracking}) used in Section~\ref{sec:convergence-lemmas}.

\subsection{Proof of Lemma~\ref{lem:strong-connectivity}}
\label{app:strong-connectivity}
\begin{proof}
Since $\widehat{\bm A}^{(k)},\overline{\bm A}\in\mathcal A_{\mathcal G}$ and
$\delta\in(0,1)$, each
$\bm A^{(k)}=(1-\delta)\widehat{\bm A}^{(k)}+\delta\overline{\bm A}$ belongs to
$\mathcal A_{\mathcal G}$.
Because $\overline{\bm A}\in\mathcal A_{\mathcal G}^{\bar\rho}$ is primitive,
$\overline{\bm A}^{B}$ is entrywise positive for some integer $B\geq1$, so
$\overline\tau:=\tau(\overline{\bm A}^{B})<1$
by~\cite[Proposition~2.1]{akelbek2009coefficients}.
Expanding any $B$-step product of mixing matrices of the form
\eqref{eq:global-reference-mixing} gives
\[
    \bm A^{(k+B-1)}\cdots\bm A^{(k)}
    =\delta^B\overline{\bm A}^{B}
      +(1-\delta^B)\bm R_k
\]
for a row-stochastic matrix $\bm R_k$. By convexity of $\tau(\cdot)$ and
$\tau(\bm R_k)\leq1$,
\[
    \tau\!\left(\bm A^{(k+B-1)}\cdots\bm A^{(k)}\right)
    \leq\delta^B\overline\tau+(1-\delta^B)
    =:\lambda_{\rm c}<1,
\]
verifying Assumption~\ref{ass:uniform-block-ergodicity} with $B_{\rm c}=B$.

For Assumption~\ref{ass:strong-connectivity}, since
$\bm A^{(k)}\geq\delta\overline{\bm A}$ entrywise, $\bm A^{(k)}$ inherits the
strong connectivity and aperiodicity (primitivity) of $\overline{\bm A}$.
Applying the same $B$-step bound to $[\bm A^{(k)}]^B$ yields
$\tau([\bm A^{(k)}]^B)\leq\lambda_{\rm c}$. Since every nonunit eigenvalue of a
row-stochastic matrix is bounded in modulus by its Dobrushin
coefficient~\cite{akelbek2009coefficients}, all nonunit eigenvalues of
$\bm A^{(k)}$ satisfy
$|\lambda_j(\bm A^{(k)})|^B\leq\tau([\bm A^{(k)}]^B)\leq\lambda_{\rm c}$.
Setting $\rhomin:=1-\lambda_{\rm c}^{1/B}>0$ therefore gives
$\bm A^{(k)}\in\mathcal A_{\mathcal G}^{\rhomin}$ for all $k\geq0$.
\end{proof}

\subsection{Proof of
Lemma~\ref{lem:objective-one-step-descent}}
\label{app:objective-descent}

\begin{proof}
Take $\bm A=\bm A^{(k+1)}$ in~\eqref{eq:pf-F-part-final}, so that
$\Prm_k^+(\bm A)=\Prm^{k+1}$ and
$\bm\pi_{\bm A}^\top\Prm^{k+1}=\Hprm^{k+1}$.
Using~\eqref{eq:rate-compatible-variation} and $\gamma_k\leq\bar\gamma$ bounds
the last term of~\eqref{eq:pf-F-part-final} by $C_1\eta_k^2/\gamma_k$ with
\begin{equation}
 C_1:=C_{\rm topo}^2\left[
 \frac{(2+L\bar\gamma)n^4C_\theta^2}{\rhomin^2}
 +\frac{3G^2n^2\bar\gamma^2}{\cmin^2\rhomin^2}\right],
 \label{eq:objective-descent-constants}
\end{equation}
yielding~\eqref{eq:objective-one-step-descent} with $C_2=3G^2/(n\cmin^2)$ and
$C_3=3L^2/(2n)$.
\end{proof}

\subsection{Proof of
Lemma~\ref{lem:consensus-error-variation}}
\label{app:J-consensus}

\begin{proof}
Recall the pointwise consensus bound~\eqref{eq:J-consensus-variation-bound}
established in Step~3 of the proof of Lemma~\ref{lem:surrogate-error-rate}
(Appendix~\ref{app:J-majorization}), which holds under
Assumptions~\mbox{\ref{ass:objective-regularity}--\ref{ass:strong-connectivity}}
and $0<\gamma_k\leq\bar\gamma$ with $q=1-\rhomin/8$.
Multiply~\eqref{eq:J-consensus-variation-bound} by $\gamma_k$ and sum over
$0\leq k<K$. Monotonicity of $\{\gamma_k\}$ gives
\[
 \sum_{k=0}^{K-1}\gamma_kq^k\leq\frac{\gamma_0}{1-q},
 \qquad
 \sum_{k=t+1}^{K-1}\gamma_kq^{k-1-t}
 \leq\frac{\gamma_t}{1-q}.
\]
Exchanging the summation order and applying~\eqref{eq:rate-compatible-variation}
to the weight-variation sum proves~\eqref{eq:weighted-consensus-bound}.
\end{proof}

\subsection{Proof of Lemma~\ref{lem:correction-tracking}}
\label{app:correction-tracking}
\begin{proof}
\smallskip\noindent\textbf{Part (i) ({\algnamediema}):}
The recursion~\eqref{eq:ema_tracker_update} preserves row stochasticity of
$\bm Y^k$. Define
\begin{align*}
    D_k&:=\max_{i,j}
       \|\bm e_i^\top\bm Y^k-\bm e_j^\top\bm Y^k\|_1,\\
    b_k&:=\|\bm\pi_{\bm A^{(k)}}^\top(\bm Y^k-\bm I)\|_1.
\end{align*}
Since $\bm\pi_{\bm A^{(k)}}^\top\bm Y^k$ is a convex combination of the rows of
$\bm Y^k$, each diagonal entry $c_i^k=Y_{ii}^k$ satisfies
$|c_i^k-[\bm\pi_{\bm A^{(k)}}]_i|\leq D_k+|[\bm\pi_{\bm A^{(k)}}^\top(\bm Y^k-\bm I)]_i|$,
and summing the squares over $i$ gives
\begin{equation}
    E_c^k\leq2n(D_k^2+b_k^2).
    \label{eq:ema-error-decomposition}
\end{equation}

Unrolling~\eqref{eq:ema_tracker_update} over $B_{\rm c}$ steps and applying
Assumption~\ref{ass:uniform-block-ergodicity} to
$\bm A^{(k+B_{\rm c})}\cdots\bm A^{(k+1)}$ yields
\begin{equation}
    D_{k+B_{\rm c}}
    \leq\lambda_{\rm c}D_k
       +2\sum_{r=k}^{k+B_{\rm c}-1}\zeta_r.
    \label{eq:ema-row-spread-recursion}
\end{equation}
Young's inequality and Cauchy--Schwarz give
\[
    D_{k+B_{\rm c}}^2
    \leq\rho_DD_k^2
       +C_D\sum_{r=k}^{k+B_{\rm c}-1}\zeta_r^2,
\]
with $\rho_D:=(1+\lambda_{\rm c}^2)/2<1$ and
$C_D:=4B_{\rm c}(1+\lambda_{\rm c}^2)/(1-\lambda_{\rm c}^2)$.
Multiplying by $\gamma_{k+B_{\rm c}}$, summing over $0\leq k<K-B_{\rm c}$, and
using monotonicity of $\{\gamma_k\}$ together with $D_k\leq2$ for the first
$B_{\rm c}$ indices gives
\begin{align}
    (1-\rho_D)\sum_{k=0}^{K-1}\gamma_kD_k^2
    &\leq4B_{\rm c}\gamma_0
      +C_DB_{\rm c}\sum_{k=0}^{K-1}\gamma_k\zeta_k^2.
    \label{eq:ema-weighted-row-spread}
\end{align}

For $b_k$, write
$\Delta\bm\pi_k:=\bm\pi_{\bm A^{(k+1)}}-\bm\pi_{\bm A^{(k)}}$.
Perron invariance rewrites the mean-bias update as
\begin{align*}
    \bm\pi_{\bm A^{(k+1)}}^\top(\bm Y^{k+1}-\bm I)
    &=(1-\zeta_k)\bm\pi_{\bm A^{(k)}}^\top(\bm Y^k-\bm I)\\
    &\quad+(1-\zeta_k)\Delta\bm\pi_k^\top(\bm Y^k-\bm I).
\end{align*}
Since $\|\bm Y^k-\bm I\|_\infty\leq2$, \eqref{eq:perron-perturbation}
and~\eqref{eq:rate-compatible-variation} imply
\begin{equation}
    b_{k+1}
    \leq(1-\zeta_k)b_k
       +\frac{2n^2C_{\rm topo}}{\rhomin}\eta_k.
    \label{eq:ema-bias-recursion}
\end{equation}
Convexity of the square then gives
\[
    b_{k+1}^2
    \leq(1-\zeta_k)b_k^2
       +\left(\frac{2n^2C_{\rm topo}}{\rhomin}\right)^2
        \frac{\eta_k^2}{\zeta_k}.
\]
Multiplying by $w_k:=\gamma_k/\zeta_k$ and summing over $k$ telescopes the
left-hand side (since $b_0=0$ and $\{w_k\}$ is nonincreasing), yielding
\begin{equation}
    \sum_{k=0}^{K-1}\gamma_kb_k^2
    \leq\left(\frac{2n^2C_{\rm topo}}{\rhomin}\right)^2
       \sum_{k=0}^{K-1}\frac{\gamma_k\eta_k^2}{\zeta_k^2}.
    \label{eq:ema-weighted-bias}
\end{equation}
Combining~\eqref{eq:ema-weighted-row-spread} and~\eqref{eq:ema-weighted-bias}
with~\eqref{eq:ema-error-decomposition} proves~\eqref{eq:ema-weighted-correction-bound}.

\smallskip\noindent\textbf{Part (ii) ({\algnamedicol}):}
We first show that there exists an integer $B_{\rm p}\geq1$ such that
\begin{equation}
    \left\|
    [({\bm A}^{(k)})^\top]^{B_{\rm p}}
    -\bm\pi_{\bm A^{(k)}}\bm1^\top
    \right\|_2
    \leq\frac12,
    \qquad \forall k\geq0.
    \label{eq:uniform-frozen-contraction}
\end{equation}
Define $\bm M^{(k)}:=(\bm A^{(k)})^\top-\bm\pi_{\bm A^{(k)}}\bm1^\top$, which
satisfies
$[\bm M^{(k)}]^m=[(\bm A^{(k)})^\top]^m-\bm\pi_{\bm A^{(k)}}\bm1^\top$
for every $m\geq1$, as well as $\|\bm M^{(k)}\|_2\leq2\sqrt n$ and
$\rho(\bm M^{(k)})\leq1-\rhomin$ by Assumption~\ref{ass:strong-connectivity}.
Suppose for contradiction that no such $B_{\rm p}$ exists. Then for every
$m\geq1$ there exists $k_m\geq0$ with $\|[\bm M^{(k_m)}]^m\|_2>1/2$. Since the
sequence $\{\bm M^{(k_m)}\}_{m\geq1}$ is bounded in $\mathbb R^{n\times n}$, it
has a convergent subsequence $\bm M^{(k_{m_j})}\to\bm M$ as $j\to\infty$. By
continuity of the spectral radius, $\rho(\bm M)\leq1-\rhomin<1$. Applying
Gelfand's formula~\cite{Horn_Johnson_1985}
($\lim_{r\to\infty}\|\bm M^r\|_2^{1/r}=\rho(\bm M)$) to $\bm M$ yields a fixed
integer $r_0\geq1$ with $\|\bm M^{r_0}\|_2\leq1/4$. Since
$[\bm M^{(k_{m_j})}]^{r_0}\to\bm M^{r_0}$, we have
$\|[\bm M^{(k_{m_j})}]^{r_0}\|_2\leq1/2$ for all sufficiently large $j$.
Writing $m_j=q_jr_0+s_j$ with $0\leq s_j<r_0$ and using
$\|\bm M^{(k_{m_j})}\|_2\leq2\sqrt n$ gives
\begin{align*}
    &\|[\bm M^{(k_{m_j})}]^{m_j}\|_2 \\
    &\leq\|[\bm M^{(k_{m_j})}]^{r_0}\|_2^{q_j}\|\bm M^{(k_{m_j})}\|_2^{s_j}
    \leq2^{-q_j}(2\sqrt n)^{r_0}\to0
\end{align*}
as $j\to\infty$, contradicting $\|[\bm M^{(k_{m_j})}]^{m_j}\|_2>1/2$ and
establishing~\eqref{eq:uniform-frozen-contraction}.

Next, set $\bm e_c^k:=\bm c^k-\bm\pi_{\bm A^{(k)}}$ (so $\bm1^\top\bm e_c^k=0$
and $E_c^k\leq2$) and
$\bm T_k:=(\bm A^{(k+B_{\rm p})})^\top\cdots(\bm A^{(k+1)})^\top$.
Unrolling~\eqref{eq:col-stoc-recur} gives $\bm c^{k+B_{\rm p}}=\bm T_k\bm c^k$,
and adding and subtracting $[(\bm A^{(k)})^\top]^{B_{\rm p}}\bm c^k$ yields
\begin{equation}
    \bm e_c^{k+B_{\rm p}}
    =\bigl([(\bm A^{(k)})^\top]^{B_{\rm p}}
       -\bm\pi_{\bm A^{(k)}}\bm1^\top\bigr)\bm e_c^k
       +\bm r_c^k,
    \label{eq:col-stoc-frozen-expansion}
\end{equation}
where
$\bm r_c^k:=\bigl(\bm T_k-[(\bm A^{(k)})^\top]^{B_{\rm p}}\bigr)\bm c^k
+\bm\pi_{\bm A^{(k)}}-\bm\pi_{\bm A^{(k+B_{\rm p})}}$.
Telescoping the matrix product (using spectral norm $\leq\sqrt n$ for products
of column-stochastic matrices) and applying~\eqref{eq:perron-perturbation}
gives
\begin{equation}
    \|\bm r_c^k\|_2
    \leq\left(\sqrt2\,nB_{\rm p}+\frac{n^2}{\rhomin}\right)
       \sum_{t=k}^{k+B_{\rm p}-1}
       \|\bm A^{(t+1)}-\bm A^{(t)}\|_F.
    \label{eq:col-stoc-remainder-bound}
\end{equation}
Applying $\|\bm u+\bm v\|_2^2\leq2\|\bm u\|_2^2+2\|\bm v\|_2^2$
to~\eqref{eq:col-stoc-frozen-expansion}, together
with~\eqref{eq:uniform-frozen-contraction}, Cauchy--Schwarz,
and~\eqref{eq:rate-compatible-variation}, yields
\begin{equation}
    E_c^{k+B_{\rm p}}
    \leq\frac12 E_c^k
       +C\sum_{t=k}^{k+B_{\rm p}-1}\eta_t^2,
    \label{eq:col-stoc-block-error}
\end{equation}
with $C=2B_{\rm p}(\sqrt2\,nB_{\rm p}+n^2/\rhomin)^2C_{\rm topo}^2$.
Multiplying by $\gamma_{k+B_{\rm p}}$ and summing over $k$ as
in~\eqref{eq:ema-weighted-row-spread} gives
\[
    \frac12\sum_{k=0}^{K-1}\gamma_kE_c^k
    \leq2B_{\rm p}\gamma_0
       +CB_{\rm p}\sum_{k=0}^{K-1}\gamma_k\eta_k^2,
\]
proving~\eqref{eq:col-weighted-correction-bound}.
\end{proof}

\subsection{Proof of Lemma~\ref{lem:closed-loop-topology}}
\label{app:closed-loop-trackers}
\begin{proof}
Let $\bm Z^k$ and $\bm S^k$ stack the tracker states, and define
\[
    \widetilde{\bm Z}^k:=\bm Z^k-\Prm^k,
    \qquad
    \widetilde{\bm S}^k:=\bm S^k-\bm H^k.
\]
Write $D_2(\bm X):=\max_{i,j}\|\bm X_{i,:}-\bm X_{j,:}\|_2$ and
$V_k:=\sum_{t=0}^{k-1}\gamma_t\|\bm A^{(t+1)}-\bm A^{(t)}\|_F$, and let $C$
denote a generic finite constant independent of $k$.

\smallskip\noindent\textbf{Step 1 (Disagreement of tracker errors):}
Subtracting $\Prm^{k+1}$ and $\bm H^{k+1}$ from
\eqref{eq:edge-parameter-tracker}--\eqref{eq:edge-gradient-tracker} gives
\begin{align*}
    \widetilde{\bm Z}^{k+1}
    &=\bm A^{(k+1)}\widetilde{\bm Z}^k
      +(\bm A^{(k+1)}-\bm I)\Prm^k,\\
    \widetilde{\bm S}^{k+1}
    &=\bm A^{(k+1)}\widetilde{\bm S}^k
      +(\bm A^{(k+1)}-\bm I)\bm H^k.
\end{align*}
By Lemma~\ref{lem:strong-connectivity}, multi-step row mixing contracts row
disagreement geometrically with some factor $\vartheta\in(0,1)$.
Since $\gamma_{k+1}/\gamma_k\to1$, $\vartheta^k+\sum_{t=0}^{k-1}\vartheta^{k-1-t}\gamma_t\leq C\gamma_k$.
Applying this contraction to~\eqref{eq:didgd_update_a_matrix} gives
$D_2(\Prm^k)\leq C\gamma_k$; since the forcing terms in the
$\widetilde{\bm Z}^k$ and $\widetilde{\bm S}^k$ recursions have row diameters
$\mathcal O(D_2(\Prm^k))$ and $\mathcal O(1)$, respectively,
\[
    D_2(\Prm^k)+D_2(\widetilde{\bm Z}^k)\leq C\gamma_k,
    \qquad
    D_2(\widetilde{\bm S}^k)\leq C.
\]

\smallskip\noindent\textbf{Step 2 (Drift of tracker means):}
Define $\bm m_Z^k:=\bm\pi_{\bm A^{(k)}}^\top\widetilde{\bm Z}^k$ and
$\bm m_S^k:=\bm\pi_{\bm A^{(k)}}^\top\widetilde{\bm S}^k$, which both start at
zero. Left-multiplying the error recursions by $\bm\pi_{\bm A^{(k+1)}}^\top$
and using $(\bm\pi_{\bm A^{(k+1)}}-\bm\pi_{\bm A^{(k)}})^\top\bm1=0$ gives
\begin{align*}
    \bm m_Z^{k+1}-\bm m_Z^k
    &=(\bm\pi_{\bm A^{(k+1)}}-\bm\pi_{\bm A^{(k)}})^\top
      \bigl(\widetilde{\bm Z}^k-\bm1\widetilde{\bm Z}_{1,:}^k\bigr),\\
    \bm m_S^{k+1}-\bm m_S^k
    &=(\bm\pi_{\bm A^{(k+1)}}-\bm\pi_{\bm A^{(k)}})^\top
      \bigl(\widetilde{\bm S}^k-\bm1\widetilde{\bm S}_{1,:}^k\bigr).
\end{align*}
Lemma~\ref{lem:perron-perturbation}, Step~1, and $\gamma_k\leq\gamma_t$
($t<k$) therefore imply $\|\bm m_Z^k\|\leq CV_k$ and
$\gamma_k\|\bm m_S^k\|\leq CV_k$. Combining the mean and disagreement bounds
with boundedness of $\Prm^k,\bm H^k$ and~\eqref{eq:decentralized-edge-residual}
yields
\begin{equation}
    \max_i\bigl(
       \|\bm z_i^k\|_2+\gamma_k\|\bm s_i^k\|_2
       +\|\bm r_i^k\|_2
    \bigr)\leq C(1+V_k).
    \label{eq:closed-loop-tracker-bounds}
\end{equation}

\smallskip\noindent\textbf{Step 3 (Closing the variation bound):}
Let $\Delta\widehat{\bm a}_i:=\widehat{\bm a}_i^{(k+1)}-\widehat{\bm a}_i^{(k)}$.
Since $\bm1^\top\Delta\widehat{\bm a}_i=0$, projection optimality and
Cauchy--Schwarz give
\begin{align*}
    \frac{\|\Delta\widehat{\bm a}_i\|_2^2}{\eta_k}
    &\leq-\left\langle\bm r_i^k,\,
      (\Prm_{\mathcal N_i}^k-\prm_i^k\bm1^\top)
      \Delta\widehat{\bm a}_i\right\rangle\\
    &\leq\sqrt n\,D_2(\Prm^k)\|\bm r_i^k\|_2
      \|\Delta\widehat{\bm a}_i\|_2.
\end{align*}
Using $D_2(\Prm^k)\leq C\gamma_k$ and~\eqref{eq:closed-loop-tracker-bounds}
gives
$\|\bm A^{(k+1)}-\bm A^{(k)}\|_F\leq C\eta_k\gamma_k(1+V_k)$, or equivalently,
\[
    1+V_{k+1}
    \leq(1+C\eta_k\gamma_k^2)(1+V_k).
\]
Since $V_0=0$ and $\sum_{t\geq0}\eta_t\gamma_t^2<\infty$, iterating gives
\begin{equation}
    1+V_k
    \leq\exp\!\left(C\sum_{t\geq0}\eta_t\gamma_t^2\right)
    <\infty.
    \label{eq:closed-loop-feedback-bound}
\end{equation}
Thus $\|\bm z_i^k\|_2$, $\gamma_k\|\bm s_i^k\|_2$, $\|\bm r_i^k\|_2$, and
$\|\bm g_i^k\|_2\leq\sqrt n C_\theta\|\bm r_i^k\|_2$ are uniformly bounded, and
$\gamma_k\leq\gamma_0$ yields~\eqref{eq:rate-compatible-variation}.
\end{proof}

\bibliographystyle{IEEEtran}
\bibliography{refs}

\vfill

\end{document}